\documentclass[11pt,a4paper]{article}
\usepackage{amsmath,amssymb,amsthm,latexsym}
\usepackage{geometry}
\usepackage{hyperref}
\usepackage{amscd}
\usepackage[all]{xy}
\usepackage{hyperref}
\usepackage{mathrsfs}
\usepackage{fancyhdr}
\usepackage{marvosym}
\usepackage{subcaption}
\usepackage{titlesec}
\usepackage{stmaryrd}
\usepackage{xcolor}
\usepackage{float}
\usepackage{tabularx}
\usepackage{graphicx}
\newtheorem{theorem}{Theorem}[section]
\newtheorem{lemma}[theorem]{Lemma}
\newtheorem{proposition}[theorem]{Proposition}
\newtheorem{corollary}[theorem]{Corollary}

\newtheorem{remark}[theorem]{Remark}
\newtheorem{thm}{Theorem}
\newtheorem*{cor}{Corollary 1}

\numberwithin{equation}{section}

\DeclareMathOperator{\tr}{tr}

\DeclareMathOperator{\rank}{rank}
\DeclareMathOperator{\im}{im}
\DeclareMathOperator{\Span}{span}
\DeclareMathOperator{\pr}{pr}
\DeclareMathOperator{\Spec}{Spec}
\DeclareMathOperator{\Div}{div}
\newcommand{\R}{\mathbb R}
\newcommand{\dd}{\mathrm d}
\newcommand{\colA}{\mathbf a}
\newcommand{\colB}{\mathbf b}
\newcommand{\ip}[2]{\langle #1,#2\rangle}
\newcommand{\EE}{\mathcal E}
\newcommand{\WW}{\mathcal W}
\newcommand{\HH}{\mathcal H}
\newcommand{\D}{\mathcal D}
\newcommand{\Om}{\Omega}
\newcommand{\TY}{\widehat Y}
\newcommand{\CF}{\mathcal F}
\newcommand{\BB}{\mathcal B}
\newcommand{\LL}{\mathcal L}
\newcommand{\cyc}{\sum_{\rm cyc}}
\newcommand{\doi}[1]{\mbox{\href{https://doi.org/#1}{\nolinkurl{doi:#1}}}}
\newcommand{\iu}{\mathrm i}
\newcommand{\CY}{\mathsf Y}
\newcommand{\CP}{\mathsf P}
\newcommand{\mK}{\mathsf K}
\newcommand{\mJ}{\mathsf J}
\newcommand{\mG}{\mathsf G}

\newcommand{\step}[1]{\par\smallskip\noindent\emph{#1.}\enspace\ignorespaces}
\newcommand{\guide}[1]{\par\medskip\noindent\textbf{#1.}\enspace\ignorespaces}
\allowdisplaybreaks[2]
\title{On the Geometry of Proper Dupin Hypersurfaces with Constant Lie Curvatures}
\author{Jianquan Ge\textsuperscript{1},\quad Tongzhu Li\textsuperscript{2},\quad Changping Wang\textsuperscript{3},\quad Zhenxiao Xie\textsuperscript{\Letter~4},\quad Yi Zhou\textsuperscript{1}}
\date{}

\hypersetup{hidelinks,
  pdftitle={On the geometry of proper Dupin hypersurfaces with constant Lie curvatures},
  pdfauthor={Jianquan Ge, Tongzhu Li, Changping Wang, Zhenxiao Xie, Yi Zhou},
  pdfsubject={The Codazzi cubic on the complexified normal cone},
  pdfkeywords={Dupin hypersurface, Lie sphere geometry, isoparametric hypersurface, curvature sphere}}

\begin{document}
\maketitle
\footnotetext[1]{School of Mathematical Sciences, Laboratory of Mathematics and Complex Systems, Beijing Normal University, Beijing 100875, P. R. China. Email: {jqge@bnu.edu.cn}, {yizhou@bnu.edu.cn}}
\footnotetext[2]{Department of Mathematics, Beijing Institute of Technology, Beijing 100081, China. Email: {litz@bit.edu.cn}}
\footnotetext[3]{School of Mathematics and Statistics, Key Laboratory of Analytical Mathematics and Applications (Ministry of Education), FJKLAMA, Fujian Normal University, 350117 Fuzhou, P.R. China. Email: {cpwang@fjnu.edu.cn}}
\footnotetext[4]{School of Mathematical Sciences, Beihang University, Beijing 102206, China. Email: xiezhenxiao@buaa.edu.\allowbreak cn}
\begin{abstract}
For a connected, irreducible proper Dupin hypersurface with four or six distinct principal curvatures, we prove that if its Lie curvatures are constant, then it is Lie equivalent to an open subset of a complete isoparametric hypersurface. This settles both the local and global versions of a conjecture of Cecil, Chi and Jensen on proper Dupin hypersurfaces. The main geometric insight is to establish the equivalence between 
being Lie equivalent to an isoparametric hypersurface and the flatness of certain canonical plane bundles. This is inspired by the M\"obius geometry of Wintgen ideal submanifolds, i.e., submanifolds attaining equality in the DDVV inequality everywhere. To establish the flatness, the algebraic structure of the shape operators of curvature sphere maps is investigated. 
\end{abstract}

\begingroup\small
\par\endgroup

\section{Introduction}\label{sec:intro}
A hypersurface in $\mathbb{S}^n$ 
is called \emph{proper Dupin} if each principal curvature is constant along its corresponding principal leaves and the number $g$ of its distinct principal curvatures is constant. Basic examples of proper Dupin hypersurfaces are provided by isoparametric hypersurfaces. Thorbergsson~\cite{Thorbergsson1983} proved that a compact, connected proper Dupin hypersurface embedded in $\mathbb{S}^n$ satisfies $g \in \{1, 2, 3, 4, 6\}$, the same as for isoparametric hypersurfaces. 

Pinkall~\cite{Pinkall1985} proved that the proper Dupin condition is invariant under Lie sphere transformations, i.e., transformations on the space of oriented spheres preserving oriented contact. 
He established that every proper Dupin hypersurface with $g=2$ is locally Lie equivalent to a Dupin cyclide.  
Earlier, Cecil and Ryan~\cite{CR} had shown that every compact, connected proper Dupin hypersurface with $g=2$ is M\"obius equivalent to an isoparametric hypersurface (a product of spheres). Pinkall~\cite{Pinkall1985} also introduced the notion of irreducibility. A proper Dupin hypersurface is called \emph{irreducible} if it is not locally Lie equivalent to a tube, cylinder, cone, or surface of revolution over a lower-dimensional Dupin submanifold. Analogous classifications for $g=3$ were obtained by Miyaoka~\cite{Miyaoka1984} in the compact setting and by Cecil and Jensen~\cite{CJ1998} in the  irreducible setting, using the method of moving frames in Lie sphere geometry developed by Chern and Cecil~\cite{CecilChern}. 

By the work of Stolz~\cite{Stolz1999} for $g=4$ and Grove and Halperin~\cite{GroveHalperin1987} for $g=6$ (see also Fang's work \cite{Fang1999, Fang2017}), the possible multiplicities of the principal curvatures of a compact, connected proper Dupin hypersurface embedded in $\mathbb{S}^n$ coincide with those of an isoparametric hypersurface with the same $g$. However, one cannot expect a classification analogous to the $g=3$ case for $g=4$ or $g=6$. A basic class of Lie sphere invariants distinguishing proper Dupin hypersurfaces from isoparametric ones is given by the Lie curvatures, introduced by Miyaoka~\cite{Miyaoka4}.
They are defined as
\begin{equation}\label{eq:psi}
  r_j \triangleq \frac{(\kappa_j-\kappa_3)(\kappa_2-\kappa_1)}
             {(\kappa_j-\kappa_1)(\kappa_2-\kappa_3)}, \qquad 4 \le j \le g,
\end{equation}
where $\kappa_1<\cdots<\kappa_g$ are the ordered principal curvatures, with corresponding multiplicities $m_i$ and principal distributions $T_i$. In Lie sphere geometry, $r_j$ is precisely the cross ratio of the four curvature spheres corresponding to $\kappa_1, \kappa_2,\kappa_3, \kappa_j$. 
It follows that any proper Dupin hypersurface that is Lie equivalent to an isoparametric one must have constant Lie curvatures. The examples of Pinkall--Thorbergsson~\cite{PT} and of Miyaoka--Ozawa~\cite{MO} show that there exist compact proper Dupin hypersurfaces with nonconstant Lie curvatures. 

Cecil, Chi and Jensen~\cite{CCJsurvey} conjectured that every compact, connected proper Dupin hypersurface with $g=4$ or $g=6$ and constant Lie curvature is Lie equivalent to an isoparametric hypersurface. They also proposed the local version of this conjecture, with compactness replaced by irreducibility~\cite{CCJ,CJ}. 
Earlier, Miyaoka~\cite{Miyaoka4,Miyaoka6} had established the compact case under additional geometric or topological  hypotheses. 
By the results of Cecil, Chi and Jensen, both the compact and local versions of the aforementioned conjecture hold for $g=4$ when $m_1=m_3 \ge 1$, $m_2=m_4=1$, and $r_4=-1$ (see~\cite{CJ,CCJ}). Li, Qing, and Wang \cite{LiQingWang} solved this conjecture under the constancy assumption of M\"obius curvature or Laguerre curvature. 
Recently, Miyaoka~\cite{MiyaokaCMC} obtained a new characterization of isoparametricity for compact proper Dupin hypersurfaces with $g=4$ or $g=6$ under the assumptions of constant Lie curvatures and constant mean curvature; see also the recent work of Tang, Tao, and Zhou~\cite{TangTaoZhou} in this direction. 
In a recent work in the local classification of proper Dupin hypersurfaces, Ge and Zhou~\cite{GeZhou2023} constructed irreducible examples with five distinct principal curvatures of different multiplicities.

In this paper, we completely solve the conjecture of Cecil, Chi and Jensen mentioned above, in both its local and compact versions.

\begin{thm}\label{thm:A}
Let $f:M^{n-1}\to \mathbb{S}^n$ be a connected,  irreducible proper Dupin hypersurface with $g=4$ or $g=6$. If all its Lie curvatures are constant, then $f$ is Lie equivalent to an isoparametric hypersurface in $\mathbb{S}^n$. 
\end{thm}
Cecil, Chi and Jensen~\cite{CCJ} proved that every connected, compact proper Dupin hypersurface in $\mathbb{S}^n$ with $g\geq 3$ is irreducible. By Theorem~A, the compact version of their conjecture also holds. 
\begin{cor}\label{cor:compact}
Theorem~\ref{thm:A} holds with irreducibility in place of local irreducibility. For a compact
connected proper Dupin hypersurface with $g=4,6$ and constant Lie curvatures, the transformed
image is the entire Legendre lift of a complete isoparametric hypersurface.
\end{cor}
For proper Dupin hypersurfaces with $g=4$, Cecil and Jensen~\cite{CJ} established the local existence of second-order Lie frames. In such a frame, the $2\times2$ block of the Maurer--Cartan form associated with the contact plane bundle is a scalar matrix $\rho I_2$, with $\rho$ a locally defined $1$-form. This normalization extends naturally to proper Dupin hypersurfaces with $g\geq4$ and constant Lie curvatures. In fact, we can first choose a local frame of the contact plane bundle such that three of the curvature spheres are represented by the projective coordinates $[0]$, $[1]$, and $[\infty]$. The constancy of the Lie curvatures then implies that the projective coordinates $[a_i]$ of the remaining curvature spheres are also constant, which yields the existence of the desired connection $1$-form $\rho$, see Section \ref{sec:prelim} for details. 
Under the scaling $B\mapsto tB$, the $1$-form $\rho$ transforms by $\rho\mapsto\rho+\dd\log|t|$. Hence the curvature form $\Omega=\dd\rho$ is intrinsically defined. It plays a central role in characterizing proper Dupin hypersurfaces that are Lie equivalent to isoparametric ones, much as the curvature form $\dd \omega$ (see~\cite{XLMW}) does in characterizing Wintgen ideal submanifolds that are M\"obius equivalent to minimal ones. Recall that Wintgen ideal submanifolds are those attaining equality in the DDVV inequality everywhere; for related studies, see the recent survey~\cite{GLTZ}.

To explore this, we consider the curvature sphere maps from $M^{n-1}$ to the Lie quadric $\mathcal{Q}$, for definition see Section \ref{sec:prelim}. Each curvature sphere map $[Ba_i]: M^{n-1}\rightarrow \mathcal{Q}$ descends to an immersion of the local leaf space of $T_i$ into 
$\mathcal{Q}$, whose image is a smooth spacelike submanifold. 
A similar phenomenon occurs in the M\"obius geometry of Wintgen ideal submanifolds~\cite{XLMW,XLMW21}, where the conformal Gauss map defined by the mean curvature spheres descends to a Riemann surface. In fact, such submanifolds carry a canonical $2$-dimensional distribution, which can be seen directly from the equality characterization of the DDVV inequality; see~\cite{GeTang2008,Lu}. 
Inspired by this analogy and the moving frame approach to M\"obius geometry \cite{Wang,XLMW,XLMW21}, we construct a canonical lift $Y_i$ of $[Ba_i]$ and an associated dual null vector field $\widehat Y_i$.

\begin{thm}\label{thm:B}
Let $f$ be a connected, irreducible proper Dupin hypersurface in $\mathbb{S}^n$ with $g \ge 4$ and constant Lie curvatures. Then the following statements hold and are equivalent. 
\begin{enumerate}
\renewcommand{\labelenumi}{\textup{(\roman{enumi})}}
\setlength{\itemsep}{2pt}\setlength{\parsep}{0pt}
\item $f$ is Lie equivalent to an isoparametric hypersurface.
\item The curvature form satisfies $\Om = \dd\rho = 0$.
\item For some $i$, there exists a positive function $\chi_i$ such that $\ip{\dd\TY_i}{\dd\TY_i} = \chi_i \ip{\dd Y_i}{\dd Y_i}$.
\end{enumerate}
\end{thm}

In~\cite{Wang}, the canonical lift is defined using the squared norm of the trace-free part of the second fundamental form. This construction does not carry over directly to the curvature sphere map $[B\colA_i]$, since its conformal normal bundle is Lorentzian and hence the squared norm may vanish even at a non-umbilic point. To overcome this difficulty, we introduce a quartic invariant of the shape operators arising from a
positive semidefinite quadratic form $Q$ (the Gram form of shape operators) on the conformal normal bundle. 

Geometrically, each point sphere along a principal leaf determines, by orthogonal projection, a null direction in the conformal normal space of the corresponding curvature sphere map. This correspondence locally identifies each principal leaf with an open subset of the projectivized null cone. A key observation is that the connection form $\rho$ can be expressed in terms of the logarithmic derivative of $Q$ along the null cone. This leads us to complexify the normal space and investigate the possible poles of this logarithmic derivative at the zeros of $Q$. For $g=4$ and $6$, the algebraic structure of the shape operators near these zeros plays a crucial role in establishing the flatness of $\rho$.

This paper is organized as follows. In Section~\ref{sec:prelim}, we study the curvature sphere maps and the algebraic properties of their shape operators. In Section~\ref{sec:dual}, we construct the canonical lifts and their duals, and establish a flatness criterion in terms of the latter. In Section~\ref{sec:parallel}, we investigate the geometric consequences of flatness and derive a cyclic inequality by comparing the extreme eigenvalues of the shape operators at antipodal normal directions. Based on this comparison, we complete the proof of Theorem~\ref{thm:B} in Section~\ref{sec:reconstruct}. In Section~\ref{sec:single}, we study the algebraic structure of the shape operators near the zeros of the Gram form $Q$ on the complexified null cone. Finally, in Section~\ref{sec:finish}, we establish the vanishing of the curvature form $\Omega$ 
for $g=4$ and $6$, thereby completing the proof of Theorem~\ref{thm:A}.

\section{Curvature spheres and their normal null cones}\label{sec:prelim}

\subsection{Lie sphere geometry}\label{ss:line}
\begin{figure}
    \centering
    \includegraphics[width=0.5\linewidth]{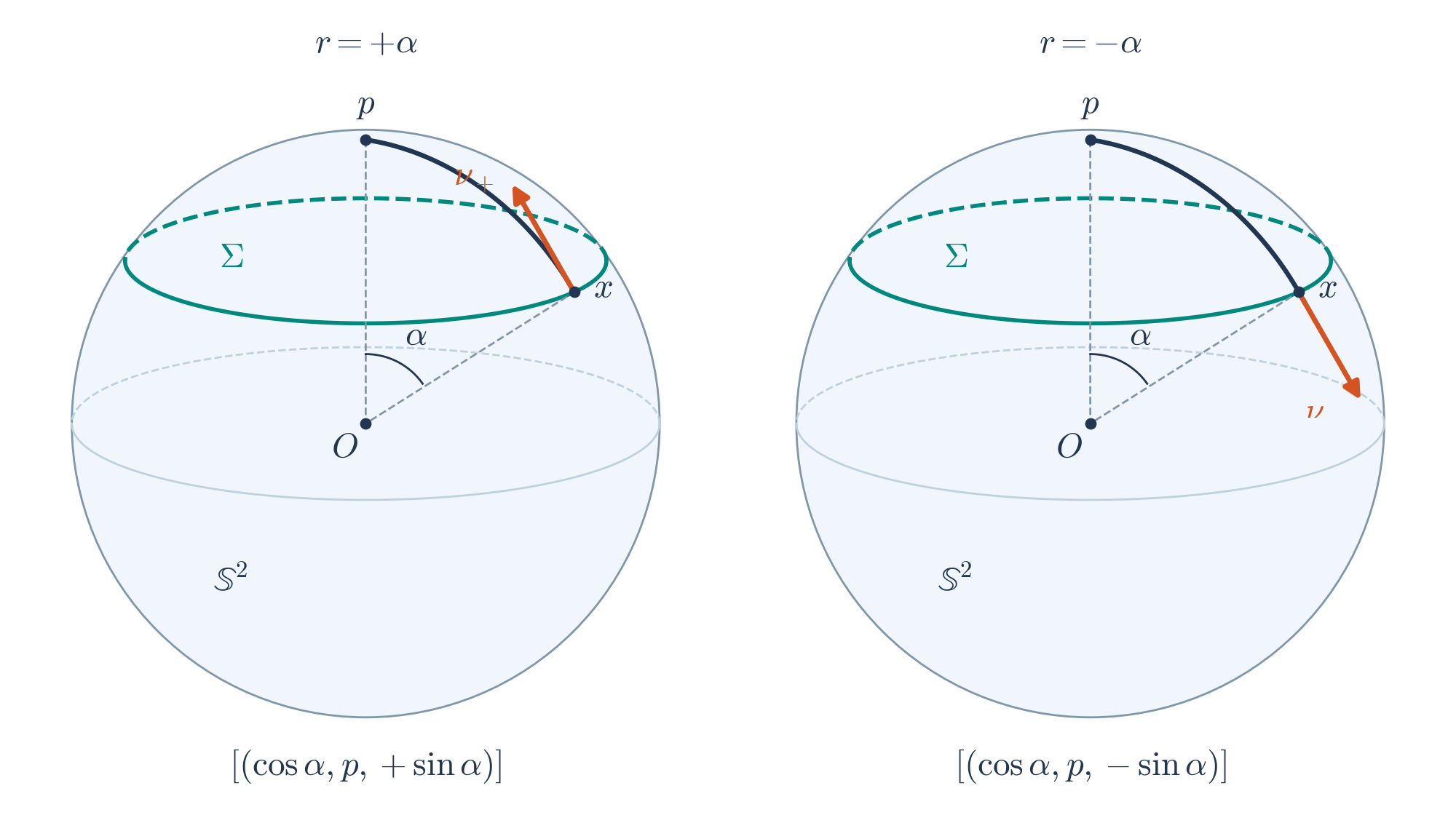}
    \caption{oriented hypersphere}
    \label{fig1}
\end{figure}

Let $\mathbb{R}^{n+3}_2$ be the Minkowski space with the inner product of signature $(n+1,2)$,
\[
 \ip{x}{y}=-x^0y^0+x^1y^1+\cdots+x^{n+1}y^{n+1}-x^{n+2}y^{n+2},~~~x,y \in \mathbb{R}^{n+3}_2.
\]
We denote by $\mathcal Q$ the projectivized null cone defined by $\ip{x}{x}=0$. It is also referred to as the \emph{Lie quadric}, which  
can be identified with the space of oriented hyperspheres and point spheres in $\mathbb S^n$ \cite{CecilLie,CecilChern}. More precisely, an oriented hypersphere with center $p\in\mathbb S^n$ and signed radius $r$ (see Figure~\ref{fig1}) corresponds to the point
\[
    [(\cos r,p,\sin r)]\in\mathcal Q.
\]
Two oriented hyperspheres represented by $[x],[y]\in\mathcal Q$ are in oriented contact if and only if $\ip{x}{y}=0$.
Hence the projective lines contained in $\mathcal Q$ parametrize the oriented contact elements of $\mathbb S^n$, and each such line corresponds to a totally isotropic $2$-plane in $\mathbb R^{n+3}_2$. We denote by $\Lambda^{2n-1}$ the set of all such projective lines. 

A \emph{Lie sphere transformation} is a projective transformation
of $\mathbb{RP}^{n+2}$ preserving the Lie quadric $\mathcal Q$.
The group of Lie sphere transformations
is isomorphic to $O(n+1,2)/\{\pm I\}$.
Note that Lie sphere transformations 
preserve oriented contact between hyperspheres
and hence act naturally on the space of oriented contact elements. M\"obius transformations form a special class of Lie sphere transformations. 

An oriented hypersurface $f:M^{n-1}\to\mathbb S^n$ with the unit normal field $\xi$ induces a map
\[
    \lambda=\Span\{F,G\}:M^{n-1}\to\Lambda^{2n-1},\qquad
\]
where
where $
    F=(1,f,0)$ and $G=(0,\xi,1).
$
Since $\ip{\dd F}{G}=0$, the map $\lambda$ is a Legendre immersion, called the \emph{Legendre lift} of $f$.
Two oriented hypersurfaces are said to be \emph{Lie equivalent} if their Legendre lifts are related by a Lie sphere transformation, up to reparametrization.

Now assume that $f: M^{n-1}\rightarrow \mathbb{S}^n$ is a proper Dupin hypersurface. We continue to use the ordered convention $\kappa_1<\cdots<\kappa_g$. 
Write \(T_i\)
for the principal distribution corresponding to the principal curvature \(\kappa_i\) and \(m_i=\dim T_i\). The $i$-th principal curvature sphere is defined to be  the oriented hypersphere tangent to $f$ whose signed radius $r_i$ satisfies $\cot r_i=\kappa_i$. Its center is given by
$
    p_i=\cos r_i\,f+\sin r_i\,\xi.
$ 
It defines the following map 
\[K_i\triangleq[\kappa_i F+G]: M^{n-1}\rightarrow \mathcal{Q},\] 
which is called the $i$-th curvature sphere map \cite{CecilLie,CecilSurvey}. Restricted on the distribution \(T_j\), we have
\[
 \dd(\kappa_i F+G)=(\dd\kappa_i)F+(\kappa_i-\kappa_j)\dd F.
\]
It follows that $K_i$ is a map of constant rank, and \(\ker\dd K_i=T_i\) since $\kappa_i$ is constant along $T_i$. 

Since the Lie curvatures are constant, we may choose a local frame $\{B_1, B_2\}$ of the contact plane bundle $\lambda$ such that each curvature sphere $K_i$ has a constant projective coordinate $\cot\theta_i$ with respect to $\{B_1, B_2\}$, with
\[
    \theta_1<\cdots<\theta_g<\theta_1+\pi.
\]
More precisely, set 
\begin{equation}\label{eq:columns}
   B=(B_1, B_2),\qquad \colA_i=\binom{\cos\theta_i}{\sin\theta_i},\qquad
    \colB_i=\binom{-\sin\theta_i}{\cos\theta_i},\qquad
    d_{ij}=\sin(\theta_j-\theta_i);
\end{equation}
then $K_i=[B\colA_i]$ for $1\leq i\leq g$. Note that for fixed projective coordinates, the frame $B$ is uniquely determined up to multiplication by a nowhere-vanishing function. Such kind of frame will be refered to as \emph{common frame}. In the sequel, we extend the indices cyclically by setting $\theta_{i+g}=\theta_i+\pi$.


For any $1\leq j\leq g$ and $X\in T_j$, it follows from $\dd K_j(X)=0$ that $\dd B(X)\colA_j$ is always parallel to $B\colA_j$. Since $TM=\bigoplus\limits_{1\leq j\leq g} T_j$, we can therefore define a $1$-form $\rho$ uniquely by $\dd B(X)\colA_j=\rho(X)B\colA_j$. 
Set 
\(L_j(X)=\bigl(\dd B(X)-\rho(X)B\bigr)\colB_j\), then 
\begin{equation}\label{eq:common}
 \dd B(X)=\rho(X)B+L_j(X)\colB_j^t,\quad X\in T_j,~~~1\leq j\leq g, 
\end{equation}
since \(\{\colA_j,\colB_j\}\) forms an orthonormal basis of $\mathbb{R}^2$. 
Note that under $B\mapsto aB$ we have
\begin{equation}\label{eq:rescale}
 \rho\mapsto\rho+\dd\log|a|,\qquad L_j\mapsto aL_j.
\end{equation}
It follows that the curvature form $\Om=\dd\rho$ is globally well defined. 
Write $B\colB_j=uF+vG$. Then, by definition,
\[
L_j(X)=(u-v\kappa_j)\dd F(X)\pmod{\lambda},\qquad X\in T_j.
\]
This coefficient is nonzero because $B\colB_j$ is linearly independent of $B\colA_j$, which represents $[\kappa_j F+G]$. Hence $L_j$ is injective on $T_j$. Moreover, we have $L_j(T_j)\perp\lambda$. Thus the following sub-bundles 
\begin{equation}\label{eq:E}
 \EE_j=L_j(T_j),\qquad \EE=\bigoplus_{1\leq j\leq g}\EE_j,\qquad \WW=\EE^\perp
\end{equation}
of $M^{n-1}\times \mathbb{R}^{n+3}_2$  are intrinsically defined. 
It is easy to see that the $\EE_j$ are mutually orthogonal and spacelike, while $\WW$ has signature $(2,2)$ and $\lambda \subset \mathcal{W} $ is maximal isotropic, i.e., 
\begin{equation}\label{eq:Wnull}
                     \WW\cap\lambda^\perp=\lambda .
\end{equation}

Set 
\[
       \CY\triangleq B_1+\iu B_2,\qquad z_j\triangleq-\sin\theta_j+\iu\cos\theta_j=i e^{i\theta_j} .
\]
By extending \(L_j\) by zero on the other distributions, we reformulate  \eqref{eq:common} as 
\begin{equation}\label{eq:complex1}
                   \dd\CY=\rho\CY+\sum_{1\leq j\leq g} z_jL_j .
\end{equation}

Let \(D\) denote the ambient flat connection. For \(U\in \Gamma(T_i)\), \(X\in T_j\), \(i\ne j\), 
projecting \(\dd^2\CY(U,X)=0\) onto \(\WW\) gives
\[
          \Om(U,X)\CY+z_j\pr_\WW D_U(L_j(X))-z_i\pr_\WW D_X(L_i(U))=0 .
\]
Multiplying this equation by $\bar z_i$ and taking imaginary parts, we obtain
\begin{equation}\label{eq:shared}
             \pr_\WW D_U(L_j(X))=\frac{\Om(U,X)}{d_{ij}}B\colA_i,
\end{equation}
where $\operatorname{Im}(\bar z_i z_j)=d_{ij}$ and $\operatorname{Im}(\bar z_i\CY)=-B\colA_i$ have been used. 
\subsection{The focal immersion}\label{subsec-focal}
Unless otherwise stated, we work locally and retain the same notation after restricting $M^{n-1}$ to a sufficiently small open subset. In particular, we may assume that  all principal foliations of $M^{n-1}$ admit smooth leaf spaces. 

Fix $i\in\{1,\ldots,g\}$. Since $\ker\dd K_i=T_i$, the constant rank theorem yields a leaf projection $\pi_i:M\to N_i$ and a spacelike immersion $\bar K_i:N_i\to\mathcal Q$ such that $K_i=\bar K_i\circ\pi_i$. We call $\bar K_i$ the $i$-th focal immersion. Let $Y$ be a lift of the focal immersion $\bar K_i$.
Since $[B\colA_i]=[Y\circ\pi_i]$, we may rescale $B$
so that $B\colA_i=Y\circ\pi_i$. We call this a \emph{descending lift} for family \(i\). Since $d\pi_i(T_i)=0$, \eqref{eq:common} yields the following. 
\begin{lemma}\label{lem-rhoi}
With this choice of $B$, the connection $1$-form $\rho$ satisfies 
$\rho(X)=0$ for any $X\in \Gamma(T_i)$. 
\end{lemma}
Write
\begin{equation}\label{eq:focal}
 d=\dim N_i=n-1-m_i,\qquad h=\ip{\dd Y}{\dd Y},\qquad
 V=\Span\{Y,\dd Y(TN_i),\Delta_hY\}^{\perp}.
\end{equation}
Here $h$ is a Riemannian metric since $\bar K_i$ is spacelike, and $\Delta_h=\tr_h\nabla^2$ denotes the Laplacian associated with $h$. Since \(\ip
YY=0\), taking the trace of its second derivative gives \(\ip{Y}{\Delta_hY}=-\tr_h h=-d\). Thus the
normal vectors \(Y,\Delta_hY\) span a Lorentz plane. It follows that 
\(V\) has signature \((m_i+1,1)\) and rank \(k=m_i+2\). We call it the \emph{conformal normal bundle} of $\bar K_i$.   Let $g_V$ and $\nabla^V$ denote its metric and induced connection, respectively.

For a section $z$ of $V$, define the shape operator $A_z$ by
\[
h(A_zX,U)=\ip{D_X\dd Y(U)}{z},\qquad \forall X,U\in\Gamma(TN_i).
\]
Clearly, $A_z$ is self-adjoint and trace-free. Differentiating $\ip{z}{Y}=0$ gives $\ip{D_Xz}{Y}=0$, which means the component of $D_Xz$ in the Lorentz plane $\Span\{Y,\Delta_hY\}$ lies in $\R Y$. Hence we can define a $1$-form $\ell_z$ on $N_i$ such that
\begin{equation}\label{eq:weingarten}
 D_Xz=\nabla^V_Xz-\dd Y(A_zX)+\ell_z(X)Y.
\end{equation} 

For $p\in M$, put $y=\pi_i(p)$. As $p$ varies along the fiber $\pi_i^{-1}(y)$, the point spheres $[F(p)]$ remain in oriented contact with the fixed curvature sphere $[Y(y)]$. This observation leads us to associate a null normal direction to each point of the fiber. To this end, let $P_y$ denote the orthogonal projection onto $V_y$ and consider $P_y(F(p))$. 
Since $\lambda(p)\perp\dd Y(T_yN_i)$ and 
$\ip{Y}{\Delta_hY}=-d$, we have
\[
    P_y(v)=v+\frac1d\ip{v}{\Delta_hY}Y,
    \qquad v\in\lambda(p), 
\]
and $P_y(v+Y)=P_y(v)$. Since $F(p)$ can be written as a linear combination of $Y(y)=B(p)\colA_i$ ang $B(p)\colB_i$, it follows that 
$$Z(p)\triangleq P_y(B(p)\colB_i)\sslash P_y(F(p)). $$

For convenience, put
\begin{equation}\label{eq:constants}
    c_i=\frac1d\sum_{j\ne i}m_j\cot(\theta_j-\theta_i),
    \qquad
    \mu_j=\cot(\theta_j-\theta_i)-c_i,
    \qquad
    \beta_i=\sum_{j\ne i}m_j\mu_j^2.
\end{equation}

\begin{lemma}\label{lem:null}
The null section $Z$ of $\pi_i^*V$ is given by
\[
    Z=B(\colB_i+c_i\colA_i).
\]
Its associated shape operator $A_Z$ has eigenvalues $\mu_j$, with corresponding eigenspaces $\dd\pi_i(T_j)$ for $j\ne i$. Moreover, the map $p\mapsto[Z(p)]$ locally identifies each principal leaf $\pi_i^{-1}(y)$ with an open subset of the projectivized null cone of $V_y$.
\end{lemma}

\begin{proof}
Put $W=B\colB_i$. By \eqref{eq:common}, on $T_j$ ($j\ne i$), we have
\[
    \dd Y=\rho Y-d_{ij}L_j,\qquad
    \dd W=\rho W+\cos(\theta_j-\theta_i)L_j.
\]
Since $W\perp\dd Y$, for $X\in T_j$ and $U\in T_yN_i$,
\[
    \ip{D_X\dd Y(U)}{W}
    =-\ip{\dd Y(U)}{\dd W(X)}
    =\cot(\theta_j-\theta_i)h(\dd\pi_i X,U).
\]
Taking the trace gives $\frac1d\ip{\Delta_hY}{W}=c_i$.
Hence the projection formula yields $Z=W+c_iY$, and thus
\begin{equation}\label{eq:dZ}
    \dd Y=\rho Y-d_{ij}L_j,\qquad
    \dd Z=\rho Z-\mu_j(\dd Y-\rho Y).
\end{equation}
The assertion about $A_Z$ follows immediately from the Weingarten formula. 

By Lemma~\ref{lem-rhoi} we have $\dd Z=L_i$ on $T_i$. Since $L_i(T_i)$ is spacelike, it intersects $\R Z$ trivially. Thus the map $p\mapsto[Z(p)]$ defined on the principal leaf $\pi_i^{-1}(y)$ has rank $m_i$, equal to the dimension of the projectivized null cone of $V_y$.  The assertion follows from the inverse function theorem.
\end{proof}
Define the Gram form $Q$ and the associated self-adjoint
endomorphism $S$ of $V$ by
\begin{equation}\label{eq:Gram}
    Q(z,w)=\beta_i^{-1}\tr(A_zA_w),\qquad
    g_V(Sz,w)=Q(z,w).
\end{equation}
Then $Q(Z,Z)=1$. 
\begin{remark}\label{rem:cone}
Lemma~\ref{lem:null} will be used repeatedly in conjunction 
with the following algebraic observation.

In a Lorentzian vector space $(V, g_V)$ of dimension
at least three. A linear form vanishing on a nonempty open
subset of the null cone vanishes identically, while a
quadratic form with the same property is a scalar multiple
of $g_V$.
Indeed, by homogeneity and real analyticity, it suffices
to consider forms vanishing on the entire null cone.
The linear case follows since null vectors span $V$.
For a quadratic form $P$, fix a unit timelike vector $t$.
For every unit vector $v\in t^\perp$, we have
\[
  0=P(t\pm v,t\pm v)
   =P(t,t)\pm2P(t,v)+P(v,v).
\]
Thus $P(t,v)=0$ and $P(v,v)=-P(t,t)$.
By polarization, $P=-P(t,t)g_V$.
\end{remark}

\subsection{Horizontal differentiation}\label{ss:hor}

For a tensor field depending on $y\in N_i$ and $z\in V_y$, let $\D_X$ denote the covariant derivative in the direction $X\in T_yN_i$, induced by the Levi-Civita connection of $h$ on the tangent indices and by parallel transport of $z$ under $\nabla^V$. For instance,
\[
    (\D_X A)_z(U)
    =\nabla_X(A_zU)-A_z(\nabla_XU),
\]
where $z$ is extended locally so that $\nabla_X^V z=0$ at $y$.

For \(X\in T_yN_i\), let \(X^h\) be its lift to
\(\HH_i=\bigoplus_{j\ne i}T_j\). We use the abbreviations
\begin{equation}\label{eq:alpha}
 A=A_z,\quad s=Q(z,z),\quad T_X=\D_XA,\quad
 R(X)=\tfrac12(\nabla_XQ)(z,z),\quad \alpha_z=R/s\quad(s>0).
\end{equation}
In particular \(\D_Xs=2R(X)\), so that $\alpha_z$ describes the logarithmic
derivative of $s$ 
in the horizontal directions. We suppress the subscript on \(\alpha_z\) when the normal argument is
clear.

\begin{lemma}\label{lem:cod}
Let $X,U,W\in T_yN_i$. The following identities hold.

\begin{enumerate}
\item[(i)] For the normalized null normal field $Z$, we have
\begin{equation}\label{eq:horizontal}
    \nabla^V_{X^h}Z=\rho(X^h)Z,\qquad
    \rho(X^h)=-\alpha_Z(X).
\end{equation}
Moreover, for any null vector $z\in V_y$ with $Q(z,z)>0$,
\begin{equation}\label{eq:ell}
    \ell_z=-\alpha_z\circ A_z.
\end{equation}

\item[(ii)] For any $z\in V_y$, the cubic form
\begin{equation}\label{eq:C}
    C_z(X,U,W)
    =h(T_XU,W)+\ell_z(X)h(U,W)
\end{equation}
is totally symmetric.

\item[(iii)] The curvature form $\Om$ satisfies
\begin{equation}\label{eq:curvature}
    \Om(X^h,U^h)
    =\ip{R^V(X,U)Z}{SZ}
    =h([A_Z,A_{SZ}]X,U),
\end{equation}
where $R^V(X,U)\triangleq[\nabla^V_X,\nabla^V_U]-\nabla^V_{[X,U]}$ denotes the curvature form of $V$.
\end{enumerate}
\end{lemma}
\begin{proof}
(i) Comparing the $V$- and $Y$-components of \eqref{eq:dZ} with the Weingarten formula \eqref{eq:weingarten}, we obtain
\[
    \nabla^V_{X^h}Z=\rho(X^h)Z,\qquad
    \ell_Z(X)=\mu_j\rho(X^h)
\]
for $X^h\in T_j$ ($j\ne i$). The first identity extends by linearity to all $X\in T_yN_i$. Differentiating $Q(Z,Z)=1$ along $X^h$ gives
\[
    0=(\nabla_XQ)(Z,Z)+2Q(\nabla^V_{X^h}Z,Z)
     =2R_Z(X)+2\rho(X^h).
\]
Since $Q(Z,Z)=1$, this proves \eqref{eq:horizontal}.
Moreover, since $A_Z$ acts by $\mu_j$ on $\dd\pi_i(T_j)$, the second identity yields
\[
    \ell_Z(X)=\rho((A_ZX)^h)=-\alpha_Z(A_ZX).
\]

To establish \eqref{eq:ell} for arbitrary null normals, consider the homogeneous cubic polynomial
\[
    z\longmapsto Q(z,z)\ell_z(X)+R_z(A_zX).
\]
By the preceding identity, it vanishes at $Z(p)$ for every $p\in\pi_i^{-1}(y)$. Since $[Z]$ locally parametrizes the projectivized null cone of $V_y$, it vanishes on the entire null cone by homogeneity and real analyticity. Dividing by $Q(z,z)$ gives \eqref{eq:ell} whenever $Q(z,z)>0$.

(ii) Let $\nabla^\perp$ denote the ordinary normal connection of the immersion $Y$. Since
\[
    \nabla^\perp_XY=0,\qquad A_Y=-I,\qquad
    \nabla^\perp_Xz=\nabla^V_Xz+\ell_z(X)Y,
\]
we have
\[
    \nabla_X(A_z)-A_{\nabla^\perp_Xz}
    =T_X-\ell_z(X)A_Y
    =T_X+\ell_z(X)I.
\]
The Codazzi equation therefore gives
\[
    C_z(X,U,W)=C_z(U,X,W).
\]
On the other hand, the self-adjointness of $T_X$ implies that $C_z$ is symmetric in its last two arguments. Hence $C_z$ is totally symmetric.

(iii) 
By \eqref{eq:horizontal} and $Q(Z,Z)=1$, we have
\(
    \ip{\nabla^V_{X^h}Z}{SZ}=\rho(X^h).
\)
For any vertical vector field $W$, differentiating $Q(Z,Z)=1$ along the fiber gives
\(
    \ip{\nabla^V_WZ}{SZ}=0=\rho(W).
\)
Consequently,
\[
    \ip{\nabla^V Z}{SZ}=\rho.
\]
Using \eqref{eq:horizontal} again, we obtain
\begin{align*}
   \Om(X^h,U^h)=\dd\rho(X^h,U^h) =X^h(\rho(U^h))-U^h(\rho(X^h))
      -\rho([X^h,U^h])
    =\ip{R^V(X,U)Z}{SZ}.
\end{align*}
Finally, since $\nabla^\perp Y=0$, the $V$-component of $R^\perp(X,U)v$ is $R^V(X,U)v$ for any $v\in V_y$. The Ricci equation thus reads
\begin{equation}\label{eq:ricci}
    \ip{R^V(X,U)v}{w}
    =h([A_v,A_w]X,U),\qquad v,w\in V_y.
\end{equation}
Taking $v=Z$ and $w=SZ$ completes the proof of \eqref{eq:curvature}.
\end{proof}
\begin{remark}
    It turns out that the dependence of $\alpha_z$ on the null direction $z$ is highly related to the curvature $\Om$. In fact, for $U\in\Gamma(T_i)$, and $X\in \Gamma(TN_i)$, it follows from  $\rho|_{T_i}=0$, $[U,X^h]\in\Gamma(T_i)$ and   \eqref{eq:horizontal} that 
\begin{equation}\label{eq:direct}
 \Om(U,X^h)=U(\rho(X^h))
 =-U\big(\alpha_Z(X)\big)
 =-\left.\dd_z\big(\alpha_z(X)\big)\right|_{z=Z}
       \big(\dd Z(U)\big).
\end{equation}
Thus, if $\alpha_z$ is independent of the null direction $[z]$, then $\iota_{T_i}\Om=0$. In the next section, we will show that the latter further implies $\Om=0$ wherever $\rank Q\ge2$.
\end{remark}
\subsection{Recovering the scale derivative from a spectral projection}

By Lemma~\ref{lem:null} and homogeneity, the polynomial identity
\begin{equation}\label{eq:finite}
  \prod_{j\ne i}(A_z^2-\mu_j^2sI)=0
\end{equation}
holds on the entire null cone. Thus, for $s>0$, the spectrum of $A_z/\sqrt{s}$ is contained in the fixed set $\Sigma_i=\{\pm\mu_j:j\ne i\}$. By Lagrange interpolation on $\Sigma_i$, the corresponding
spectral projections (depending on the normal variable $z$) are smooth $(1,1)$-tensor fields on
$N_i$ and have locally
constant ranks.

We shall show that $\alpha_z$ can be recovered from any nontrivial spectral projection of $A_z$. For convenience, we choose $\{e_a\}$ as a local $h$-orthonormal frame, and set 
\[
  \Div_{\D}P\triangleq \sum_{a=1}^d(\D_{e_a}P)e_a,\qquad u\odot v\triangleq u\otimes v^\flat+v\otimes u^\flat, ~u,v\in \Gamma(TN_i).
\]

\begin{proposition}\label{prop:div}
Let $z\in V_y$ be a null vector with $s>0$, and $P_\lambda$ be the orthogonal projection onto the  eigenspace $E_\lambda$ of $A_z$, then
\begin{equation}\label{eq:transport}
\D_{P_\lambda X}P_\lambda=P_\lambda X\odot(I-P_\lambda)\alpha_z^\sharp, ~~X\in\Gamma(TN_i). 
\end{equation}
Moreover, if $P$ is a sum of some distinct eigenprojections 
$P_\lambda$ and has rank $m$, then
\begin{equation}\label{eq:div}
  \Div_{\D}P=(mI-dP)\alpha_z^\sharp.
\end{equation}
In particular, if $0<m<d$, then
\begin{equation}\label{eq:inverse}
  \alpha_z^\sharp=
  \left(\frac{I-P}{m}-\frac{P}{d-m}\right)\Div_{\D}P.
\end{equation}
\end{proposition}

\begin{proof}
For simplicity, write $A=A_z$ and $\alpha=\alpha_z$. Let $P_\lambda$ be the orthogonal projection onto the eigenspace $E_\lambda$ of $A$, where $\lambda=\mu\sqrt{s}$. Differentiating $AP_\lambda=\lambda P_\lambda$ and using $\D_X\lambda=\lambda\alpha(X)$ for any $X\in \Gamma(TN_i)$, we obtain
\[
  P_\lambda T_XP_\lambda=\lambda\alpha(X)P_\lambda.
\]
For $e,e'\in E_\lambda$ and $U\in E_\nu$ with $\nu\ne\lambda$, the symmetry of $C$ and \eqref{eq:ell} give
\begin{align*}
 h(T_e e',U)
 =C(U,e,e')
 =h(T_Ue,e')+\ell_z(U)h(e,e')
 =(\lambda-\nu)\alpha(U)h(e,e'),
\end{align*}
where $h(T_Ue,e')=h(T_UP_\lambda e,P_\lambda e')=h(P_\lambda T_UP_\lambda e,e')$ has been used. 
On the other hand, differentiating $AP_\lambda=\lambda P_\lambda$ along $e$ gives
$T_ee'+A(\D_eP_\lambda)e'=(\D_e\lambda)e'+\lambda(\D_eP_\lambda)e'$.
Taking the inner product with $U$, we obtain
\[
  (\lambda-\nu)h((\D_eP_\lambda)e',U)
  =h(T_e e',U).
\]
It follows that
\[
 (\D_eP_\lambda)e'
 =h(e,e')(I-P_\lambda)\alpha^\sharp,
\]
since differentiating $P_\lambda^2=P_\lambda$ shows that $\D_eP_\lambda e'\in E_\lambda^\perp$. 
By self-adjointness, this proves \eqref{eq:transport}. 

To compute the divergence, let $P$ be any spectral projection of rank $m$. For a unit eigenvector $e\in E_\lambda$, we have proved 
$
  (\D_eP_\lambda)e=(I-P_\lambda)\alpha^\sharp.
$
For $\nu\ne\lambda$, differentiating $P_\nu P_\lambda=0$ along $e$ yields
\[
  (\D_eP_\nu)e
  =-P_\nu(\D_eP_\lambda)e
  =-P_\nu\alpha^\sharp.
\]
Summing over the eigenspaces defining $P$, we obtain
\[
  (\D_eP)e=h(Pe,e)
  \alpha^\sharp-P\alpha^\sharp.
\]
Taking the sum over an orthonormal eigenbasis proves \eqref{eq:div}. Formula \eqref{eq:inverse} follows from 
\[
 (mI-dP)^{-1}
 =\frac{I-P}{m}-\frac{P}{d-m}.
\]
\end{proof}
\section{The canonical frame and spectral projections}\label{sec:dual}
Throughout this section, when considering a focal immersion, we suppress the index $i$ whenever there is no ambiguity, and write $d=\dim N_i$ and $k=\rank V_i$. 
\subsection{The canonical lift of a focal map}

We now construct a canonical lift of the focal immersion using the trace-free part of $S$,
\[
    \mathring{S}=S-\frac{\tr S}{k}I.
\]
We first establish the following algebraic lemma.

\begin{lemma}\label{lem:positive}
Suppose that $\rank Q\geq2$. Then all eigenvalues of $S$ are real, and $S$ has a positive eigenvalue whose eigenspace is positive definite. Moreover, $\tr((\mathring{S})^2)>0$.
\end{lemma}

\begin{proof}
Choose a pseudo-orthonormal basis of $V$ in which $g_V$ is represented by $J=\operatorname{diag}(-1,1,\ldots,1)$. Since $Q$ is positive semidefinite, its square root $Q^{1/2}$ is well defined. As matrices, $S=JQ=JQ^{1/2}Q^{1/2}$ has the same characteristic polynomial as the symmetric matrix $Q^{1/2}JQ^{1/2}$. Hence all eigenvalues of $S$ are real. 

Since $\rank Q\geq2$, there exists $x\ne0$ such that $Q^{1/2}x$ is spacelike. By the Rayleigh quotient principle,
\[
\lambda_{\max}(Q^{1/2}JQ^{1/2})
\geq\frac{x^TQ^{1/2}JQ^{1/2}x}{x^Tx}>0,
\]
so $S$ has a positive eigenvalue. 
It also has a nonpositive eigenvalue. In fact, if $Q$ is nonsingular, then 
$Q^{1/2}JQ^{1/2}$ is congruent to $J$ and hence
has exactly one negative eigenvalue by Sylvester's
law of inertia. If $Q$ is singular, then $0$ is an
eigenvalue of $S$. Consequently, $\mathring{S}$ has a nonzero eigenvalue, which implies $\tr((\mathring{S})^2)>0$.

Finally, if $Sv=\nu v$ with $\nu>0$ and $v\ne0$, then $v$ is spacelike by 
$
    \nu g_V(v,v)=Q(v,v)>0,
$
where we have used $v\notin \ker Q=\ker S$. 
\end{proof}

On the open set where $\rank Q\geq2$, define 
\begin{equation}\label{eq:canonical}
    Y_i\triangleq\left(\frac{k\beta_i^2}{k-1}
    \tr((\mathring{S})^2)\right)^{1/4}Y,
    \qquad h_i\triangleq\ip{\dd Y_i}{\dd Y_i}.
\end{equation}
We claim that this definition is independent of the choice of lift. Indeed, under a change $Y\to aY$ for a nowhere-vanishing function $a$, it is straightforward to verify that $V$ is unchanged and  
\[
   h\to a^2h,\qquad
   D_X\dd Y(U)\to aD_X\dd Y(U),\qquad
   A_z\to a^{-1}A_z,\qquad
   \beta_i S\to a^{-2}\beta_i S,
\]
Thus $Y_i$ is well defined up to sign, and $h_i$ is uniquely determined. We call $Y_i$ the \emph{canonical lift} of the focal immersion $\bar K_i$, and $h_i$ the \emph{M\"obius metric} of $\bar K_i$. 
\subsection{An associated null vector field along principal leaves}

As in the study of the M\"obius geometry of Wintgen ideal submanifolds \cite{XLMW}, in this subsection we define an associated null vector field $\TY_i$ for the canonical lift $Y_i$ and investigate its variation along the principal leaves.

Let $B$ be an arbitrary common 
frame, not necessarily the one used in Subsection~\ref{subsec-focal}. Choosing the sign of $Y_i$,
we may write
$Y_i=u_iB\colA_i, 
$
with $u_i>0.$
Consider the rescaled frame $B^{(i)}=u_iB$, the connection form with respect to $B^{(i)}$ is given by
$
    \omega_i=\rho+\dd\log u_i.
$
Since $Y_i$ descends to $N_i$, we have $\omega_i|_{T_i}=0$. Thus, for each $p\in M$ with $y=\pi_i(p)$, there exists a unique covector $b_p\in T_y^*N_i$ such that
\[
    (\omega_i)_p=b_p\circ(\dd\pi_i)_p.
\]
Note that $b_p$ may vary along the fiber $\pi_i^{-1}(y)$.

For simplicity, in the following, we write $Y=Y_i$ and $h=h_i$. Following the M\"obius geometry of submanifolds \cite{Wang}, define
\[
    H_Y=\frac1d\Delta_hY,\qquad
    N^0=-H_Y-\frac12\ip{H_Y}{H_Y}Y.
\]
Then $N^0\in V^\perp$ satisfies
\[
    \ip{N^0}{N^0}=0,\qquad
    \ip{N^0}{Y}=1,\qquad
    \ip{N^0}{\dd Y}=0.
\]
Inspired by the definition of an adapted frame for Wintgen ideal submanifolds \cite{XLMW}, we consider the linear map 
\[
    \eta_p:T_yN_i\longrightarrow V_y^\perp,\qquad
    \eta_p(X)=\dd Y(X)-b_p(X)Y.
\]
By \eqref{eq:dZ}, in the frame $B^{(i)}$ we have
\[
    \eta_p(\dd\pi_i X)=-d_{ij}L_j(X),
    \qquad X\in T_j,\quad j\ne i.
\]
Since $\ip{\eta_p(X)}{\eta_p(U)}=h(X,U)$, the map $\eta_p$ is an isometry from $T_yN_i$ onto $\bigoplus_{j\ne i}\EE_j(p)$. 
We further define
\begin{equation}\label{eq:dual}
    \TY_i=N^0+\dd Y(b_p^\sharp)-\frac12|b_p|_h^2Y.
\end{equation}
A straightforward computation shows that $\TY_i$ is the unique null vector satisfying
\[
    \ip{\TY_i}{Y}=1,\qquad \ip{\TY_i}{\eta_p}=0.
\]
Thus the triple $\{Y_i,\TY_i,\eta\}$ determines a canonical
decomposition of $\pi_i^*V^\perp$ over $M^{n-1}$,
\[
  \pi_i^*V^\perp
  =\operatorname{span}\{Y_i,\TY_i\}
  \oplus \eta(\pi_i^*TN_i).
\]
We will call $\TY_i$ the associated null vector field of $Y_i$. 
Unlike $Y_i$, the dual vector field $\TY_i$ need not be constant along the fibers of $\pi_i$. The following proposition shows that its variation along these fibers is governed by the curvature form $\Om$. Since the connection $1$-form $\omega_i$ vanishes on $T_i$, it follows that for any $U\in \Gamma(T_i)(p)$, the covector  $\iota_U\Om$
annihilates $T_i(p)$ and hence may be regarded as an element of $T_y^*N_i$.

\begin{proposition}\label{prop:vertical}
Denote by $\iota_U\Om$ the metric dual
of the covector $\Om(U,\cdot)$, then we have  
\begin{equation}\label{eq:vertical}
{D_U\widehat Y_i
=\eta_p\big((\iota_U\Omega)^{\sharp_h}\big),}
\end{equation}
and 
the following conditions are equivalent, 
\[
\mathrm{(i)}~ \TY_i\text{ descends locally to }N_i;\quad
\mathrm{(ii)}~\iota_U\Om=0,~\forall U\in \Gamma(T_i);\quad
\mathrm{(iii)}~\omega_i=0;\quad
\mathrm{(iv)}~\Om=0.
\]
\end{proposition}

\begin{proof}

Along the fiber $\pi_i^{-1}(y)$, the covectors $b_p$ take values in the fixed vector space $T_y^*N_i$. Let $U\in\Gamma(T_i)$ and let $X^h$ be the horizontal
lift of a vector field $X$ on $N_i$. Since
$[U,X^h]\in\Gamma(T_i)$ and $\omega_i|_{T_i}=0$, we have
\[
 U(b(X))=U(\omega_i(X^h))
 =\dd\omega_i(U,X^h)=\Om(U,X^h).
\]
Since only $b$ varies along the fiber in \eqref{eq:dual},
differentiating \eqref{eq:dual} along $U$ yields
\begin{align*}
 D_U\TY_i
 =\dd Y\big((\iota_U\Om)^{\sharp_h}\big)
   -b\big((\iota_U\Om)^{\sharp_h}\big)Y=\eta_p\big((\iota_U\Om)^{\sharp_h}\big), 
\end{align*}
which proves \eqref{eq:vertical}. Since $\eta_p$ is an isometry, 
\textup{(i)} and \textup{(ii)} 
are equivalent.

We next prove that \textup{(ii)} implies \textup{(iii)}. Under condition \textup{(ii)}, the preceding calculation shows that $b$ is constant along each fiber and hence defines a local one-form $b$ on $N_i$. 
Differentiating $Q(Z,Z)=1$ along $X^h$ and using \eqref{eq:horizontal}, we obtain
\[
  (\nabla_X Q)(Z,Z)+2b(X)Q(Z,Z)=0.
\]
Since $b$ descends to $N_i$ and $[Z]$ ranges over an open subset of the projectivized null cone of $V_y$, the quadratic form $\nabla_X Q+2b(X)Q$ is a scalar multiple of $g_V$. Taking the trace-free part gives
\[
  \nabla_X \mathring S=-2b(X)\mathring S.
\]
On the other hand, the canonical normalization \eqref{eq:canonical} implies $\tr((\mathring S)^2)$ is a positive constant. So we obtain
\[
    0=\dd\tr((\mathring S)^2)
     =-4\tr((\mathring S)^2)b.
\]
Thus $b=0$ and consequently $\omega_i=0$.

Finally, the implications
$\textup{(iii)}\Rightarrow\textup{(iv)}
\Rightarrow\textup{(ii)}$
follow immediately from $\Om=\dd\omega_i$. This proves the equivalence of the four conditions.
\end{proof}

The preceding proposition also yields a characterization of flatness in terms of the M\"obius  metrics associated with different curvature sphere maps.

\begin{corollary}\label{cor:metrics}
Suppose that all canonical frames are defined. Then $\Om=0$ if and only if, for any three distinct indices $i,j,l$, the restrictions of 
$g_i=\pi_i^*h_i$ and $g_j=\pi_j^*h_j$ to $T_l$ satisfy  
\begin{equation}\label{eq:metric}
    g_i|_{T_l}
    =\left(\frac{u_i d_{il}}{u_j d_{jl}}\right)^2
    g_j|_{T_l},
\end{equation}
i.e., they are proportional by a constant factor.
\end{corollary}

\begin{proof}
Restricting \eqref{eq:common} to $T_l$ gives
\[
    g_i|_{T_l}
    =u_i^2d_{il}^2\ip{L_l}{L_l},
    \qquad i\ne l.
\]
Then the conclusion follows from the equivalence of the vanishing of $\Omega$ and the constancy of $u_i/u_j$.  
By Proposition~\ref{prop:vertical}, $\Om=0$ implies $\dd\log u_i=-\rho$ for every $i$. Hence all ratios $u_i/u_j$ are locally constant. 
Conversely, if these ratios are locally constant, then $\omega_i=\rho+\dd\log u_i$ is independent of $i$. Since $\omega_i|_{T_i}=0$ and $TM=\bigoplus_iT_i$, we obtain $\omega_i=0$. 
Thus $\Om=0$.
This proves \eqref{eq:metric} and the equivalence of \textup{(ii)} and \textup{(iii)}.
\end{proof}
\section{Flatness and round sections of the null cone}
\label{sec:parallel}

In this section, we investigate the relationship between flatness and the geometry of the normalized null normals. We first show that, together with local irreducibility, flatness forces the normalized null normals along each principal leaf to lie on a round section of the null cone, i.e., the intersection of the null cone with a spacelike affine hyperplane.  Conversely, we establish flatness by a cyclic comparison of the extreme eigenvalues of the shape operators.

\subsection{Parallelism of the Gram form}

\begin{proposition}\label{prop:parallel}
Suppose that $\Om=0$. Then one can locally choose a common frame $B$ with $\rho=0$. In this frame, each $B\colA_i$ descends to $N_i$, and the corresponding focal immersion satisfies
\begin{equation}\label{eq:parallel}
  \ell=0,\qquad \nabla Q=0.
\end{equation}
\end{proposition}

\begin{proof}
Since $\dd\rho=\Om=0$, we may assume $\rho=0$ after a common rescaling of $B$. It follows from \eqref{eq:common} that each $B\colA_i$ descends to $N_i$. Fix $i$. By \eqref{eq:horizontal} and \eqref{eq:ell}, we have
\[
  \ell_Z=0,\qquad (\nabla_XQ)(Z,Z)=0
\]
for every $X\in \Gamma(TN_i)$. Since $[Z]$ ranges over an open subset of the projectivized null cone, by the observation following Lemma~\ref{lem:null},
we obtain $\ell=0$ and, for every $X\in TN_i$,
$\nabla_XQ=0$. So $\nabla_XQ$ is a scalar multiple of $g_V$.
Equivalently, $\nabla_XS$ is a scalar multiple of $I$.
Taking the trace gives $\nabla \mathring S=0$. Put  $\tau=\frac1k\tr S$, we further obtain  
\begin{equation}\label{eq:trace}
  \nabla Q=\dd\tau\otimes g_V.
\end{equation}
It remains to show that $\dd\tau=0$.

Suppose first that $\rank Q=1$ at $y\in N_i$. Since $\dim\ker Q=k-1\ge2$, we may choose a unit spacelike vector $v\in\ker Q$. For any local extension of $v$, the function $Q(v,v)$ attains its minimum at $y$. As $Q(v,\cdot)=0$ there, \eqref{eq:trace} gives
\[
  0=\dd(Q(v,v))
=(\nabla Q)(v,v)+2Q(\nabla^Vv,v)
=(\nabla Q)(v,v)=\dd\tau
\]
at $y$.

Suppose now that $\rank Q\ge2$ at $y$. By Lemma~\ref{lem:positive}, $S_y$ has a positive eigenvalue $\nu$ with positive definite eigenspace. Since $\mathring S$ is parallel, this eigenspace extends to a parallel subbundle
\[
  E=\ker\big(\mathring S-(\nu-\tau(y))I\big).
\]
Its orthogonal complement $W$ in $V$ is also parallel. Thus $R^V(X,U)$ preserves $E$, and the Ricci equation \eqref{eq:ricci} yields
\begin{equation}\label{eq:commute}
  [A_v,A_w]=0,\qquad v\in E,\quad w\in W.
\end{equation}

Choose a unit vector $v\in E_y$ and a unit timelike vector $w\in W_y$. Since $Q(v,w)=g_V(S_y v, w)=0$, the two null vectors $w\pm v$ satisfy
\[
 \gamma\triangleq Q(w\pm v,w\pm v)=Q(w,w)+\nu>0.
\]
By \eqref{eq:trace} and $g_V(w\pm v,w\pm v)=0$, these values are preserved under parallel transport along any curve through $y$. Moreover, $A_{w+v}$ and $A_{w-v}$ commute by \eqref{eq:commute}. Simultaneous diagonalization, together with \eqref{eq:finite} and $2A_v=A_{w+v}-A_{w-v}$, gives
\begin{equation}\label{eq:diffspec}
  2\Spec A_v\subset
  \{\sqrt{\gamma}(a-b):a,b\in\Sigma_i\},
\end{equation}
where $\Sigma_i=\{\pm\mu_j:j\ne i\}$
is a finite set. 
Consequently, along any such curve, $Q(v,v)=\beta_i^{-1}\tr(A_v^2)$, as a continuous function, takes only finitely many values and is hence constant. By \eqref{eq:trace}, this implies $\dd\tau=0$.
\end{proof}

\subsection{The effect of local irreducibility}

We say that $Q$ is a \emph{square on the null cone} if there exists a real linear functional $L\in V_y^*$ such that
\[
  Q(z,z)=L(z)^2
  \qquad\text{whenever }\ip zz=0.
\]
Note that it is independent of the choice of lift and projective coordinates, since such changes multiply $Q$ by a positive factor.

\begin{proposition}\label{prop:round}
Suppose that $\Om=0$ and that $f$ is locally irreducible. Then, for each curvature sphere map, $\dim\ker Q\le1$ and $Q$ is a square on the null cone.
\end{proposition}

\begin{proof}
Choose a common frame with $\rho=0$. By Proposition~\ref{prop:parallel}, $\ker Q$ is a parallel subbundle of $V$. For any section $u$ of $\ker Q$, \eqref{eq:Gram} gives $A_u=0$. Since $\ell=0$, the Weingarten formula reduces to
\[
  D_Xu=\nabla_X^Vu.
\]
Thus $\ker Q$ is a fixed subspace of the ambient space. As the focal lift $Y$ is orthogonal to this subspace, local irreducibility implies $\dim\ker Q\le1$.

In particular, $\rank Q\ge2$. Retain the notation $E,W,\nu$ from the proof of Proposition~\ref{prop:parallel}. Fix a unit vector $v\in E_y$ and a nonzero eigenvalue $c$ of $A_v$, which exists since $Q(v,v)=\nu>0$. For every future-directed unit timelike vector $w\in W_y$, \eqref{eq:diffspec} gives
\[
  2c=(a-b)\sqrt{Q(w,w)+\nu}
\]
for some $a,b\in\Sigma_i$.

Since $c\ne0$, the function $Q(w,w)$ takes only finitely many values on the future sheet of the unit hyperboloid
$g_V(w,w)=-1$ in $W_y$ and is therefore constant by continuity
and connectedness. Let $a$ denote this constant value. By homogeneity,
$
  Q(w,w)=-a\,g_V(w,w)
$
for every timelike vector $w\in W_y$. Since the timelike
cone is open in $W_y$ and both sides are quadratic in $w$,
the identity holds on all of $W_y$.

If $\dim W\ge2$, then $g_V|_W$ is indefinite. The positive semidefiniteness of $Q$ would imply $Q|_W=0$ and hence $W\subset\ker Q$, contradicting $\dim\ker Q\le1$. Thus $W=\R w$. Decomposing any null vector $z$ with respect to $V_y=E_y\oplus\R w$, we obtain
\[
  Q(z,z)=(Q(w,w)+\nu)\ip wz^2.
\]
This proves the assertion.
\end{proof}

\subsection{Round sections of the null cone}\label{sec:round}

For the remainder of this section, we assume only that each focal Gram form $Q$ has rank at least two and is a square on the null cone.

Fix $i$ and choose a lift $Y$ of the corresponding focal immersion. Since $Q$ is a square on the null cone of $V_y$, there exists $L\in V_y^*$ such that $Q-L\otimes L$ vanishes on this cone. Hence, by Remark~\ref{rem:cone},
\[
  Q=L\otimes L+\delta g_V
\]
for some $\delta\in\R$. Evaluating on a spacelike vector in $\ker L$ gives $\delta\ge0$, while the rank assumption excludes equality. Hence $\ker L$ contains no timelike vector. Nor can it contain a nonzero null vector $u$, since otherwise
\[
  Q(u,u)=0,\qquad
  Q(u,\cdot)=\delta g_V(u,\cdot)\ne0,
\]
contradicting the positive semidefiniteness of $Q$. Thus $L^\sharp$ is timelike.

The endomorphism $S$ has eigenvalues $\delta$ and $\delta+\ip{L^\sharp}{L^\sharp}$ on $\ker L$ and $\R L^\sharp$, respectively. Since $L(Z)^2=1$, the normalized null normals lie on a round section of the null cone given by
\begin{equation}\label{eq:round}
  Z=R_i(t_i+v),\qquad
  \ip{t_i}{t_i}=-1,\quad
  \ip v{t_i}=0,\quad \ip vv=1,
\end{equation}
where $R_i^{-2}=-\ip{L^\sharp}{L^\sharp}$ is the gap between the two eigenvalues, and $t_i=\pm R_iL^\sharp$ is chosen so that $\ip Z{t_i}=-R_i$. Both $R_i$ and $t_i$ are locally smooth, since the timelike eigenvalue is simple. By Lemma~\ref{lem:null}, $v$ ranges over an open subset of the unit sphere in $t_i^\perp\cap V_y$ along each principal leaf.

We now express the geometry of these round sections in a common frame $B$. Equip $M$ with the Riemannian metric for which the distributions $T_j$ are mutually orthogonal and each $L_j:T_j\to\EE_j$ is an isometry. Let $\{X_a\}$ be an adapted orthonormal frame. We write $a\in j$ if $X_a\in T_j$ and set $e_a=L_j(X_a)$.

\begin{lemma}\label{lem:H}
There exist spacelike vector fields $H_i\in\WW$ such that
\begin{equation}\label{eq:H}
  \pr_{\WW}D_{X_b}e_a=\delta_{ab}H_i
  \quad(a,b\in i),\qquad
  \ip B{H_i}=-\colB_i.
\end{equation}
Writing $C_{ij}=\ip{H_i}{H_j}$, we have
\begin{equation}\label{eq:leaf}
  \left.(\rho+\tfrac12\dd\log C_{ii})\right|_{T_i}=0.
\end{equation}
In the frame corresponding to \eqref{eq:round}, $H_i=-v/R_i\in V$, and the compression of $A_{H_i}$ to the $\mu_j$-eigenspace of $A_Z$ is $-C_{ij}I/d_{ij}$ for $j\ne i$.
\end{lemma}

\begin{proof}
First choose $B$ so that $B\colA_i=Y$. Along a principal leaf over $y$, the normal space $V_y$ is fixed. By \eqref{eq:dZ} and \eqref{eq:round},
\[
  \EE_i=R_i\dd v(T_i),\qquad
  \EE_j\subset V_y^\perp\quad(j\ne i).
\]
Consequently,
\[
  V_y=\EE_i\oplus\Span\{t_i,v\},\qquad
  V_y\cap\WW=\Span\{t_i,v\}.
\]
For $a,b\in i$, we have $D_{X_b}e_a\in V_y$. Since $t_i$ and $R_i$ are constant along the leaf,
\[
  \ip{D_{X_b}e_a}{t_i}=0,\qquad
  \ip{D_{X_b}e_a}v
  =-\ip{e_a}{D_{X_b}v}
  =-\frac{\delta_{ab}}{R_i}.
\]
Thus $\pr_{\WW}D_{X_b}e_a=\delta_{ab}H_i$ with $H_i=-v/R_i$. Differentiating $\ip B{e_a}=0$ along $X_a$ and using \eqref{eq:common} gives $\ip B{H_i}=-\colB_i$, where the pairing is taken columnwise.

In this frame, $\rho|_{T_i}=0$ and $C_{ii}=R_i^{-2}$ is constant along the leaf. Under a rescaling $B\mapsto aB$, replacing $X_b$ by $a^{-1}X_b$ leaves $e_b$ unchanged. Hence
\[
  H_i\mapsto a^{-1}H_i,\qquad
  C_{ij}\mapsto a^{-2}C_{ij},\qquad
  \rho\mapsto\rho+\dd\log|a|.
\]
This proves \eqref{eq:H} and \eqref{eq:leaf} in any common frame.

Finally, for $a,b\in j$ with $j\ne i$, put $\bar X_a=\dd\pi_i(X_a)$. Differentiating
\[
  \dd Y(X_a)=\rho(X_a)Y-d_{ij}e_a
\]
along $X_b$ and pairing with $H_i\in V_y$, we obtain
\[
  h(A_{H_i}\bar X_b,\bar X_a)
  =-d_{ij}\delta_{ab}C_{ij},\qquad
  h(\bar X_b,\bar X_a)=d_{ij}^2\delta_{ab}.
\]
The assertion about the compression follows.
\end{proof}

\subsection{A cyclic comparison of the extreme eigenvalues}

The antipodal point of $Z$ on the round section \eqref{eq:round} is
\[
  Z^-=R_i(t_i-v)=Z+2R_i^2H_i.
\]
By Lemma~\ref{lem:null}, the characteristic polynomial of $A_Z=R_i(A_{t_i}+A_v)$ is constant on an open subset of the unit sphere. Since its coefficients are polynomial in $v$, it is constant on the entire sphere. In particular, $A_Z$ and $A_{Z^-}$ have the same eigenvalues with the same multiplicities, even when $Z^-$ is not attained along the principal leaf.

Extend the indices cyclically by setting $\theta_{i+g}=\theta_i+\pi$ and $H_{i+g}=-H_i$. Write
\[
  \varphi_i=\theta_{i+1}-\theta_i,\qquad
  d_i=d_{i,i+1}.
\]
Since the cotangent is strictly decreasing on $(0,\pi)$, the largest and smallest eigenvalues of $A_Z$ are $\mu_{i+1}$ and $\mu_{i-1}$, respectively. Their difference is
\[
  \Delta_i=\mu_{i+1}-\mu_{i-1}
  =\cot\varphi_{i-1}+\cot\varphi_i>0.
\]

\begin{proposition}\label{prop:cycle}
Suppose that each focal Gram form has rank at least two and is a square on the null cone. Then, in any common frame, there exists a positive function $F_0$ such that
\begin{equation}\label{eq:equality}
  \Delta_i C_{ii}
  =\frac{2C_{i,i+1}}{d_{i,i+1}}=F_0
  \quad\text{for all }i,\qquad
  \rho=-\tfrac12\dd\log F_0.
\end{equation}
In particular, $\Om=0$. Moreover, denoting by $E_j^{(i)}(v)$ the $\mu_j$-eigenspace of $A_Z$ in \eqref{eq:round}, we have
\begin{equation}\label{eq:antipodal}
  E_{i+1}^{(i)}(v)=E_{i-1}^{(i)}(-v),\qquad
  m_{i+1}=m_{i-1}.
\end{equation}
\end{proposition}

\begin{proof}
Since $Z^-=Z+2R_i^2H_i$ and $R_i^2=C_{ii}^{-1}$ in the frame of \eqref{eq:round}, Lemma~\ref{lem:H} shows that the Rayleigh quotient of $A_{Z^-}$ on $E_j^{(i)}(v)$ is
\[
  \mu_j-\frac{2C_{ij}}{C_{ii}d_{ij}}.
\]
Taking $j=i+1$ and comparing with the smallest eigenvalue $\mu_{i-1}$ gives
\[
  \frac{2C_{i,i+1}}{d_i}\le\Delta_i C_{ii}.
\]
Similarly, for the $(i+1)$-st family, testing on its smallest eigenspace and comparing with its largest eigenvalue gives the second bound below. Since the ratios $C_{ij}/C_{ii}$ are independent of the common rescaling, both bounds hold in the same frame:
\begin{equation}\label{eq:ineq}
  \frac{2C_{i,i+1}}{d_i}
  \le\min\{\Delta_i C_{ii},
           \Delta_{i+1}C_{i+1,i+1}\}.
\end{equation}

We show that equality holds throughout \eqref{eq:ineq} by summing cyclically. Set
\begin{equation}\label{eq:Wi}
  W_i=\frac{H_{i-1}}{d_{i-1}}
      +\frac{H_{i+1}}{d_i}-\Delta_iH_i.
\end{equation}
Resolving $\colB_{i-1}$ and $\colB_{i+1}$ in the basis $\{\colA_i,\colB_i\}$ gives
\[
  \frac{\colB_{i-1}}{d_{i-1}}
  =\colA_i+\cot\varphi_{i-1}\colB_i,\qquad
  \frac{\colB_{i+1}}{d_i}
  =-\colA_i+\cot\varphi_i\colB_i.
\]
Hence
\[
  \frac{\colB_{i-1}}{d_{i-1}}
  +\frac{\colB_{i+1}}{d_i}
  =\Delta_i\colB_i.
\]
It follows from \eqref{eq:H} that $\ip B{W_i}=0$. Since $W_i\in\WW$, \eqref{eq:Wnull} implies that $W_i=Bq_i$ for some $q_i\in\R^2$.

As both $H_i$ and $\colB_i$ change sign after $g$ steps, we may shift indices in the following cyclic sum:
\[
\begin{aligned}
 B\sum_i q_i\colB_i^t
 =\sum_i W_i\colB_i^t=\sum_i H_i
 \left(
   \frac{\colB_{i-1}}{d_{i-1}}
   +\frac{\colB_{i+1}}{d_i}
   -\Delta_i\colB_i
 \right)^t=0.
\end{aligned}
\]
Since $B$ is injective, $\sum_i q_i\colB_i^t=0$. Taking the trace and using \eqref{eq:H}, we obtain
\[
\begin{aligned}
 0
 =-\sum_i\colB_i^tq_i
   =\sum_i\ip{H_i}{W_i}=\sum_i\frac{2C_{i,i+1}}{d_i}
   -\sum_i\Delta_i C_{ii}.
\end{aligned}
\]
Thus the two sides of each bound in \eqref{eq:ineq} have the same sum. Equality must therefore hold in both bounds for every $i$. In particular, all $\Delta_i C_{ii}$ have a common positive value $F_0$. Since the $\Delta_i$ are constant, \eqref{eq:leaf} gives
\[
  \left.(\rho+\tfrac12\dd\log F_0)\right|_{T_i}=0
  \qquad\text{for every }i.
\]
This proves \eqref{eq:equality} and hence $\Om=0$.

Finally, equality in the extreme Rayleigh quotient bounds implies
\[
  E_{i+1}^{(i)}(v)\subset E_{i-1}^{(i)}(-v),\qquad
  E_{i-1}^{(i)}(v)\subset E_{i+1}^{(i)}(-v).
\]
Since the multiplicities are unchanged under $v\mapsto-v$, we obtain $m_{i+1}\le m_{i-1}\le m_{i+1}$. Both inclusions are therefore equalities.
\end{proof}

\section{The dual lift and adjacent families}
\label{sec:reconstruct}

Under the hypotheses of Theorem~\ref{thm:B}, assume that $\Om=0$ and choose locally a common frame $B$ with $\rho=0$. By Propositions~\ref{prop:parallel} and~\ref{prop:round}, Proposition~\ref{prop:cycle} applies to every family. Recall from its proof that $W_i=Bq_i$ in \eqref{eq:Wi}. By \eqref{eq:H} and \eqref{eq:equality},
\[
  -\colB_i^tq_i=\ip{H_i}{W_i}
  =\frac{C_{i-1,i}}{d_{i-1}}
   +\frac{C_{i,i+1}}{d_i}-\Delta_i C_{ii}=0.
\]
Thus $W_i\in\R B\colA_i$. To show that $W_i$ vanishes, we consider its inner product with the dual lift $\TY_i$.

\subsection{A relation among three consecutive vectors}

By Proposition~\ref{prop:vertical}, $\TY_i$ descends to $N_i$ and $\omega_i=0$. Thus $b_p=0$ and $Y_i=u_iB\colA_i$ for some positive constant $u_i$. In particular, $\TY_i\perp\dd Y_i$ by \eqref{eq:dual}. Differentiating $\ip{\TY_i}{Y_i}=1$ and $\ip{\TY_i}{\TY_i}=0$, we obtain $\dd\TY_i\perp\Span\{Y_i,\TY_i\}$. Moreover, for any section $z$ of $V$, the Weingarten formula \eqref{eq:weingarten} gives
\[
  \ip{\dd\TY_i}z=-\ip{\TY_i}{Dz}=0,
\]
since the constant rescaling preserves $\ell=0$. It follows that $\dd\TY_i$ takes values in $\dd Y_i(TN_i)$. Hence there exists a unique endomorphism $\mathsf D_i$ of $TN_i$ such that
\begin{equation}\label{eq:dualD}
  \dd\TY_i=\dd Y_i\circ\mathsf D_i.
\end{equation}
In particular, $\mathsf D_i(y)$ is fixed along the principal leaf over $y$. We continue to compute $Z,A_Z$ and $H_j$ in the common frame $B$.

\begin{lemma}\label{lem:rec}
The vectors $H_i$ satisfy the same recurrence relation as the columns $\colB_i$, namely,
\begin{equation}\label{eq:rec}
  \frac{H_{i-1}}{d_{i-1}}
  +\frac{H_{i+1}}{d_i}=\Delta_i H_i.
\end{equation}
\end{lemma}

\begin{proof}
For $a\in j$ and $b\in k$, with $j,k\ne i$, write $\bar X_a=\dd\pi_i(X_a)$. Since $\dd Y_i(\bar X_a)=-u_i d_{ij}e_a$, differentiating $\ip{\TY_i}{e_b}=0$ along $X_a$ and using \eqref{eq:dualD} gives
\begin{align*}
  h_i(\mathsf D_i\bar X_a,\bar X_b)
  =u_i d_{ik}\ip{\TY_i}{D_{X_a}e_b}=u_i d_{ik}\delta_{ab}\ip{\TY_i}{H_j}.
\end{align*}
The last equality follows from $\TY_i\in\WW$, together with \eqref{eq:shared} for $j\ne k$ and \eqref{eq:H} for $j=k$. Since $h_i(\bar X_a,\bar X_b)=u_i^2d_{ij}^2\delta_{ab}$, writing $E_j(v)=E_j^{(i)}(v)$, we obtain
\begin{equation}\label{eq:block}
  \mathsf D_i|_{E_j(v)}=\delta_j I,\qquad
  \delta_j=\frac{\ip{\TY_i}{H_j}}{u_i d_{ij}}.
\end{equation}
In particular, $\mathsf D_i$ is self-adjoint and commutes with $A_Z$.

Along a connected leaf patch over $y$, each $\delta_j$ varies continuously in the finite spectrum of $\mathsf D_i(y)$ and hence is constant. Using the spectral projection onto $E_j(v)$, we may rewrite \eqref{eq:block} as
\[
  (\mathsf D_i-\delta_j I)
  \prod_{\ell\ne i,j}
  \frac{R_i(A_{t_i}+A_v)-\mu_\ell I}
       {\mu_j-\mu_\ell}=0.
\]
This identity is polynomial in $v$ and therefore extends to the entire unit sphere. By \eqref{eq:antipodal}, $\mathsf D_i$ acts on the common eigenspace
\[
  E_{i+1}(v)=E_{i-1}(-v)
\]
by both $\delta_{i+1}$ and $\delta_{i-1}$. Consequently, $\delta_{i+1}=\delta_{i-1}$.

Finally, since $H_i\in V$ and $\TY_i\perp V$, \eqref{eq:Wi} and \eqref{eq:block} yield
\[
  \ip{\TY_i}{W_i}
  =u_i(\delta_{i+1}-\delta_{i-1})=0.
\]
As $W_i\in\R Y_i$ and $\ip{\TY_i}{Y_i}=1$, we conclude that $W_i=0$.
\end{proof}

\subsection{Integration of a complex vector}

By \eqref{eq:rec}, the space $\mathcal U=\Span\{H_1,\ldots,H_g\}$ is spanned by $H_1$ and $H_2$, which are linearly independent by \eqref{eq:H}. Thus $\mathcal U$ is a plane.

We claim that $\mathcal U$ is positive definite. Otherwise, since it contains spacelike vectors, its quadratic form can be written as $x_1^2-cx_2^2$ for some $c\ge0$. For any two spacelike vectors $x,y$, we have $|cx_2y_2|<|x_1y_1|$, so that $\ip xy$ has the same sign as $x_1y_1$. By \eqref{eq:equality}, consecutive vectors $H_i$ and $H_{i+1}$ have positive inner product. Hence the first coordinates of $H_1,\ldots,H_{g+1}$ must all have the same sign, contradicting $H_{g+1}=-H_1$.

Since $\WW$ has signature $(2,2)$, the plane $\Pi=\WW\cap\mathcal U^\perp$ is negative definite. By \eqref{eq:Wnull}, pairing with $B$ identifies $\Pi$ with $\R^2$, since $\Pi\cap\lambda=\{0\}$. Let $P=(P_1,P_2)$ be the unique frame of $\Pi$ satisfying $\ip BP=I$, and put
\[
  \CP=P_1+\iu P_2.
\]

\begin{proposition}\label{prop:complex}
In a common frame with $\rho=0$, the complex vector $\CP$ is constant. Its real and imaginary parts span a single fixed negative definite plane on the connected Legendre image.
\end{proposition}

\begin{proof}
Since $\dd B$ takes values in $\EE$, differentiating $\ip BP=I$ gives $\ip B{\dd\CP}=0$. Moreover, by \eqref{eq:H} and \eqref{eq:shared}, $\pr_{\WW}D_Xe_a\in\mathcal U$ for every $X$. Differentiating $\ip{\CP}{e_a}=0$ therefore yields $\ip{\dd\CP}{e_a}=0$. It follows from \eqref{eq:Wnull} that
\[
  \dd\CP=\alpha_+\CY+\alpha_-\overline{\CY}
\]
for some complex-valued one-forms $\alpha_+$ and $\alpha_-$.

For $U\in T_j$ and $X\in T_i$ with $i\ne j$, the $\EE_i$-component of $\dd^2\CP(X,U)=0$ gives, by \eqref{eq:complex1},
\[
  \big(z_i\alpha_+(U)+\bar z_i\alpha_-(U)\big)L_i(X)=0.
\]
Taking $X\ne0$ and choosing two distinct indices $i,k\ne j$, we obtain a homogeneous linear system for $\alpha_+(U)$ and $\alpha_-(U)$ with determinant
\[
  z_i\bar z_k-z_k\bar z_i=-2\iu d_{ik}\ne0.
\]
Thus both one-forms vanish on every $T_j$, and hence $\dd\CP=0$.

On overlaps, after matching the labels, a change of projective coordinates and scale replaces $L_j$ by $\gamma_jL_j$ for some $\gamma_j\ne0$. Replacing $X_a$ by $\gamma_j^{-1}X_a$ for $a\in j$ leaves $e_a$ unchanged and replaces $H_j$ by $\gamma_j^{-1}H_j$ in \eqref{eq:H}. Thus $\WW$ and $\mathcal U$, and hence $\Pi$, are independent of these choices. The locally constant planes $\Pi$ therefore agree globally by connectedness.
\end{proof}

\subsection{Spacing, normalization and projection}
\label{sec:model}

Choose a constant matrix $T\in\mathrm{GL}^+(2,\R)$ such that $-\ip PP=TT^t$ and replace $(B,P)$ by $(BT,PT^{-t})$. Choosing the unit representatives of $[T^{-1}\colA_j]$ in cyclic order, we retain the original notation. Then
\[
  \rho=0,\qquad \ip BP=I,\qquad \ip PP=-I.
\]
The columns of $B+P$ are orthonormal and perpendicular to $\Pi$, and hence form an orthonormal basis of $\mathcal U$. Since $\ip B{B+P}=I$, it follows from \eqref{eq:H} that
\[
  H_i=-(B+P)\colB_i.
\]
Moreover, the frame $B^\vee=P+\tfrac12 B$ is null and satisfies $\ip B{B^\vee}=I$.

Writing $\varphi_i=\theta_{i+1}-\theta_i$, we now have $C_{ii}=1$ and $C_{i,i+1}=\cos\varphi_i$. Thus \eqref{eq:equality} reduces to
\[
  \cot\varphi_{i-1}+\cot\varphi_i
  =\Delta_i
  =\frac{2\cos\varphi_i}{\sin\varphi_i}
  =2\cot\varphi_i.
\]
Since the cotangent is strictly decreasing on $(0,\pi)$ and the angles $\varphi_i$ sum to $\pi$, we obtain
\[
  \theta_{i+1}-\theta_i=\frac{\pi}{g}.
\]

To compute the Lie curvatures, write $[k,l]=\det(w_k,w_l)$, where $w_k$ are homogeneous coordinates of the curvature spheres. For $w_k=(\kappa_k,1)^t$, the cross-ratio $[1,2][3,j]/([1,j][3,2])$ coincides with \eqref{eq:psi}. By projective invariance, we may take $w_k=\colA_k$, so that $[k,l]=d_{kl}$. Together with \eqref{eq:antipodal}, this gives
\begin{equation}\label{eq:ratios}
  m_{i+2}=m_i,\qquad
  r_j=\frac{d_{12}d_{3j}}{d_{1j}d_{32}}
  =-\frac{\sin((j-3)\pi/g)}{\sin((j-1)\pi/g)},
  \qquad 4\le j\le g.
\end{equation}
In particular, $r_4=-1$ for $g=4$, and $(r_4,r_5,r_6)=(-\tfrac12,-1,-2)$ for $g=6$.

\step{The canonical scale}
Since $m_{i+j}=m_{i-j}$, the terms at opposite offsets in \eqref{eq:constants} cancel, giving $c_i=0$. Moreover, $C_{ii}=1$ implies $R_i=1$. Thus \eqref{eq:round} and Lemma~\ref{lem:H} give
\[
  Z=B\colB_i,\qquad
  v=-H_i=(B+P)\colB_i,\qquad
  t_i=-P\colB_i.
\]
In particular, $t_i$ is constant. Taking the tangential component of $D_Xt_i=0$ in \eqref{eq:weingarten}, we obtain $A_{t_i}=0$.

Write $Y_i=u_iB\colA_i$ in the normalized frame, where $u_i>0$ is constant by Proposition~\ref{prop:vertical}. The vector $u_i^{-1}B^\vee\colA_i$ is null, pairs to one with $Y_i$, and is perpendicular to $\EE$ as well as to $v$ and $t_i$, since $\colA_i^t\colB_i=0$. As $V_y=\EE_i\oplus\Span\{v,t_i\}$, the characterization of the dual lift in \eqref{eq:dual}, together with $\dd B^\vee=\tfrac12\dd B$, yields
\begin{equation}\label{eq:scalar}
\begin{aligned}
  \TY_i=u_i^{-1}B^\vee\colA_i,
  \qquad \dd\TY_i=\lambda_i\,\dd Y_i,\qquad
  \TY_i-\lambda_iY_i=u_i^{-1}P\colA_i,\qquad
  \lambda_i&=\frac1{2u_i^2}.
\end{aligned}
\end{equation}
Since $\pr_\Pi B=-P$, the lines $[\TY_i-\lambda_iY_i]$ are precisely the projections of the curvature spheres onto $\Pi$. Any two of them span $\Pi$.

For the lift $B\colA_i$, we have $Q(t_i,\cdot)=0$ and, for every unit vector $v\in V_y\cap t_i^\perp$,
\[
  Q(v,v)=Q(t_i+v,t_i+v)=1.
\]
By polarization, $S$ has eigenvalues $0,1,\ldots,1$. Hence $\tr((S^\circ)^2)=(k-1)/k$, and the canonical normalization \eqref{eq:canonical} gives
\begin{equation}\label{eq:two}
  \frac1{2\lambda_i}=u_i^2=\beta_i
  =\sum_{j\ne i}m_j\cot^2\frac{(j-i)\pi}{g}.
\end{equation}
In particular, $\lambda_i=1/(4m_{i+1})$ for $g=4$, and $\lambda_i=3/(40m)$ for $g=6$ with common multiplicity $m$.

\step{A single spherical model}
Since $\Pi^\perp$ is positive definite and $\lambda$ is totally isotropic, $\pr_\Pi|_\lambda$ is a bundle isomorphism. The projected curvature spheres $[P\colA_j]$ form an intrinsically defined, locally constant set of lines in $\Pi$, which is therefore fixed by connectedness.

Choose a negative orthonormal basis $p_1,p_2$ of $\Pi$ such that $[p_1]$ lies outside this finite set. Write their inverse images under $\pr_\Pi|_\lambda$ as $p_1+x$ and $p_2+\xi'$, with $x,\xi'\in\Pi^\perp$. The total isotropy of $\lambda$ implies that $x,\xi'$ are orthonormal, while the Legendre condition gives $\ip{\dd x}{\xi'}=0$.

Locally, $p_1+x=Ba$ and $p_2+\xi'=Bb$ for constant columns $a,b$, since $\pr_\Pi B=-P$ is constant. By \eqref{eq:common}, on $T_j$ we have
\[
  \dd x=(\colB_j^ta)L_j,\qquad
  \dd\xi'=(\colB_j^tb)L_j.
\]
The choice of $p_1$ ensures that $\colB_j^ta\ne0$ for every $j$. Since the spaces $\EE_j$ are mutually orthogonal, $x$ is an immersion into the unit sphere of $\Pi^\perp$ with unit normal $\xi'$ and principal curvatures
\[
  \kappa'_j=-\frac{\colB_j^tb}{\colB_j^ta}.
\]
These are distinct and constant, since $\kappa'_ja+b$ is proportional to $\colA_j$ and hence $[\kappa'_jp_1+p_2]=[P\colA_j]$.

An ambient isometry taking $p_1,p_2$ to the two negative coordinate axes induces a single Lie sphere transformation realizing this isoparametric representative. By M\"unzner's extension theorem~\cite{Munzner} (see also~\cite[Remark~9]{CR}), the connected image of $x$ lies in a complete connected isoparametric hypersurface and is open in it by the inverse function theorem. The unit normal $\xi'$ determines the corresponding branch of its Legendre lift.
\begin{proof}[Proof of Theorem~\ref{thm:B}]
Since $f$ is connected and irreducible, it is locally irreducible by \cite[Proposition~9]{CCJ}.

If \textup{(i)} holds, then for an isoparametric representative the standard frame $(F,G)$ satisfies $\rho=0$, since all principal curvatures are constant. Thus $\Om=0$ by Lie invariance. Conversely, assuming \textup{(ii)}, the preceding construction yields a single Lie sphere transformation taking $f$ to an open subset of a complete isoparametric hypersurface. This proves the equivalence of \textup{(i)} and \textup{(ii)}.

Moreover, under \textup{(ii)}, it follows from \eqref{eq:scalar} that, for every $i$,
$
  \dd\TY_i=\lambda_i\,\dd Y_i,
$
where $\lambda_i$ is a positive constant. Hence \textup{(iii)} holds with $\chi_i=\lambda_i^2$.

Finally, suppose that \textup{(iii)} holds for some $i$. For any $U\in T_i$, we have $\dd Y_i(U)=0$ and hence
\[
  \ip{D_U\TY_i}{D_U\TY_i}
  =\chi_i\ip{\dd Y_i(U)}{\dd Y_i(U)}=0.
\]
By \eqref{eq:vertical}, $D_U\TY_i$ lies in the spacelike subspace $\eta_p(T_yN_i)$ and must therefore vanish. Thus $\TY_i$ descends locally to $N_i$, and Proposition~\ref{prop:vertical} gives $\Om=0$. This completes the proof.
\end{proof}
\section{Variation along one principal leaf}\label{sec:single}

Fix a principal curvature family $i$ and choose a common frame $B$ such that $Y=B\colA_i$ descends to $N_i$. We assume neither flatness nor irreducibility. Along the leaf over $y$, the normal $Z$ varies in the fixed space $V_y$. By \eqref{eq:direct}, the dependence of $\alpha_Z$ on the null direction $[Z]$ determines $\iota_{T_i}\Om$.

\begin{proposition}\label{prop:single}
Let $g=4$ or $6$. At each $y\in N_i$ where $Q$ is not a square on the null cone, $\alpha_z$ is the same for all null $z\in V_y$ with $Q(z,z)>0$. Over this open set, $\Om=0$ and $\alpha_z$ vanishes in the canonical scale.
\end{proposition}

Recall that $\alpha_z=R/s$, where $s=Q(z,z)$ and $R=R_z$ are both quadratic in $z$. We shall prove that $R=s\gamma$ on the null cone for a one-form $\gamma$ on $N_i$. By Lemma~\ref{lem:divide} below, it suffices to show that $R$ vanishes at every smooth zero of $s$ on the complexified cone.

Suppose instead that $R/s$ has a pole at such a zero. Since the divergence of any nontrivial spectral projection of $A_z^2/s$ determines $\alpha_z$, none of these projections can extend regularly across the zero. For $g=4$, a cubic derived from the Codazzi equation forces one of them to extend. For $g=6$, the same argument initially gives only a bound on the pole of the projection onto $\ker A_z$. We use its leading coefficient to recover the three-eigenvalue argument on a single vector.

\subsection{The null cone and the spectral polynomial}\label{ss:cone}

We first verify that the locus in Proposition~\ref{prop:single} is open. In a Lorentz frame, the values of $L(1,v)^2$ at $v=\pm e_j$ bound all coefficients of $L$. Thus, for a convergent sequence of squares on the null cone, the linear square roots admit a convergent subsequence. The limiting quadratic form is therefore a square on the cone. On the complementary open set, $\rank Q\ge2$, since every positive semidefinite form of rank one is a square.

Restricting $Z$ to a local section of $\pi_i$ gives a smooth real null field $z_-$ with $Q(z_-,z_-)>0$. Choose a second real null field $z_+$ with $\ip{z_+}{z_-}=-2$. In an orthonormal frame of their common orthogonal complement, the complexified null cone has the chart
\begin{equation}\label{eq:chart}
 z=c(z_++2w+q_0(w)z_-),\qquad q_0(w)=\sum_{j=1}^{m_i}w_j^2,\qquad
 c=-\tfrac12\ip z{z_-}\ne0.
\end{equation}
Only the normal variables are complexified. Write $s=c^2s_0(w)$ and $R=c^2R_0(w)$, where $s_0,R_0$ have degree at most four and the leading term of $s_0$ is $Q(z_-,z_-)q_0^2$. A \emph{smooth zero} is a zero of $s_0$ at which $\dd_w s_0\ne0$.

\begin{lemma}\label{lem:chart}
In each fiber, $s_0$ has smooth zeros. Any polynomial of degree at most four vanishing at all such zeros is a constant multiple of $s_0$, except possibly when $m_i=1$ and $s_0$ has one real double root and two simple roots.
\end{lemma}

\begin{proof}
First, $s_0$ cannot be a square over $\mathbb C$. Indeed, if $s_0=f^2$, the leading term of $f$ is $\pm\sqrt{Q(z_-,z_-)}q_0$. Thus $f$ and $\bar f$ have the same square and leading term, so $f=\bar f$. Writing $f=a+\lambda(w)+bq_0(w)$ with $\lambda$ linear, we obtain $cf(w)=L(z)$ in \eqref{eq:chart} by setting $L(z_+)=a$, $L(z_-)=b$ and $L(w)=\lambda(w)/2$. This would make $Q$ a square on the real null cone.

For $m_i\ge2$, a repeated complex factor, together with its conjugate if necessary, would give a repeated real factor of degree at most two. The leading part of a real linear factor would divide $q_0^2$, which is positive on every nonzero real vector. A repeated real quadratic would make $s_0$ a square. Thus $s_0$ is square-free.

Regard $s_0$ as a quartic in $w_1$. Its leading coefficient is the nonzero constant $Q(z_-,z_-)$. By Gauss's lemma, it remains square-free over $\mathbb C(w_2,\ldots,w_{m_i})$, so its discriminant is not identically zero. For generic values of the remaining coordinates, the four roots are therefore distinct and give smooth zeros of $s_0$. Subtract a constant multiple of $s_0$ from the given polynomial to cancel the $w_1^4$ term. The remainder has degree at most three in $w_1$ and vanishes at all four roots for each such choice of the remaining coordinates. Hence it vanishes identically.

For $m_i=1$ the same argument applies if the roots are distinct. Real roots have even multiplicity since $s_0\ge0$ on $\mathbb R$, and nonreal roots occur in conjugate pairs. Excluding squares leaves only the stated exception.
\end{proof}

\step{The spectrum}
Write $A=A_z$ and $\det(tI-A)=\sum_{j=0}^d\sigma_j(A)t^{d-j}$. By Lemma~\ref{lem:null}, $\sigma_j^*=\sigma_j(A_Z)$ is constant. For $z$ a real multiple of $Z$, homogeneity and $Q(Z,Z)=1$ give
\[
 \sigma_j(A)^2=(\sigma_j^*)^2s^j,\qquad
 \sigma_{2j}(A)=\sigma_{2j}^*s^j.
\]
Such multiples fill an open subset of the real cone. Substitution of \eqref{eq:chart} therefore gives polynomial identities in $c,w$, valid also for complex values. Near a smooth zero we may use $s$ as a local coordinate. If $j$ is odd and $\sigma_j^*\ne0$, the two sides of the first identity would have even and odd orders of vanishing, respectively. Hence all odd coefficients vanish.

Thus for real null $z$ with $s>0$, the spectrum of $A/\sqrt{s}$ is fixed and symmetric, with equal multiplicities in opposite pairs. Since the number $g-1$ of distinct eigenvalues is odd, one of them is zero. Denote the positive eigenvalues by $a$ for $g=4$ and by $a>b>0$ for $g=6$. Self-adjointness on the real cone and polynomial continuation give
\begin{equation}\label{eq:poly}
 p_s(A)=0,\qquad p_s(T)=T\prod_{\lambda\in\Lambda_+}(T^2-\lambda^2s),
 \qquad \Lambda_+=\begin{cases}\{a\},&g=4,\\ \{a,b\},&g=6.\end{cases}
\end{equation}
For $s\ne0$, $p_s$ has simple roots and the characteristic polynomial determines their multiplicities as eigenvalues of $A$. Thus $A$ is diagonalizable over $\mathbb C$. Its eigenspaces are mutually orthogonal and nondegenerate for the complex bilinear extension of $h$. At $s=0$, $A$ may have nontrivial nilpotent blocks.

\begin{remark}
At a smooth zero of $s$, the curve $p_s(T)=0$ has type $A_1$ for $g=4$ and $D_6$ for $g=6$. In the latter case, completing the square in $s$ and rescaling gives $T(v^2-T^4)=0$. With the remaining coordinates fixed, let $T$ act by $A$ on $\mathbb C[[s]]^d$. The resulting module over the curve ring is maximal Cohen--Macaulay since it is free over $\mathbb C[[s]]$. The classification in \cite[Theorem~4.2]{Baeth} and the Krull--Schmidt theorem \cite[Chap.~1]{LW} thus give finitely many similarity classes in fixed dimension. Modulo $s^n$, the conjugacy orbits are smooth and locally closed \cite[Proposition~1.11]{Brion}. The cubic argument below treats all classes simultaneously.
\end{remark}

\step{Division on the cone}
We call a field \emph{regular} if it is smooth in the real base variables and holomorphic in the normal variables. Horizontal differentiation $\D_X$ preserves regularity for regular $X$. Indeed, parallel transport has velocity $-\Gamma^V(X)z$ in a normal frame, and the inverse of \eqref{eq:chart} divides only by $c\ne0$.

By interpolation, the spectral projections of $A^2/s$ are polynomials in $A^2/s$. In particular, the projection onto $\ker A$ is
\[
 P=\prod_{\lambda\in\Lambda_+}\left(I-\frac{A^2}{\lambda^2s}\right).
\]
Clearing denominators extends \eqref{eq:div} and \eqref{eq:inverse} from the real cone to the complex chart for $s\ne0$.

\begin{lemma}\label{lem:regular}
If a spectral projection of $A^2/s$ of rank strictly between $0$ and $d$ extends regularly across $s=0$ in a neighborhood, so does $R/s$.
\end{lemma}
\begin{proof}
Let $P_*$ be the projection and $m$ its rank. Since horizontal differentiation preserves regularity, $\Div_{\D}P_*$ extends as well. By \eqref{eq:inverse},
\[
 \alpha^\sharp=
 \left(\frac{I-P_*}{m}-\frac{P_*}{d-m}\right)\Div_{\D}P_*,
\]
and the right-hand side is regular.
\end{proof}

\begin{lemma}\label{lem:divide}
If $R$ vanishes at every smooth zero of $s$ over an open subset of the nonsquare locus, then $R=s\gamma$ on the cone there, with $\gamma=\alpha_{z_-}$.
\end{lemma}

\begin{proof}
Except in the last case of Lemma~\ref{lem:chart}, applying that lemma componentwise shows that $s_0$ divides $R_0$. In the exceptional case, vanishing at the two simple roots accounts for only two factors. We must also recover the double factor at the real root.

The locus of double roots in the base is closed by the discriminant. In its interior, the double root $\tau$ varies smoothly by the implicit function theorem applied to $\partial_w s_0$, since $\partial_w^2s_0(\tau)\ne0$. Taking $c=1$ in \eqref{eq:chart} and writing $e$ for the unit vector in the common orthogonal complement, we have
\[
 A(w)=A_{z_+}+2wA_e+w^2A_{z_-},\qquad
 s_0(w)=(w-\tau)^2q_*(w),\quad q_*(\tau)\ne0.
\]
Since $A(\tau)$ is real symmetric and $\tr(A(\tau)^2)=\beta_i s_0(\tau)=0$, it vanishes. Hence
\[
 A(w)=A(w)-A(\tau)=(w-\tau)\big(2A_e+(w+\tau)A_{z_-}\big).
\]
The factor $(w-\tau)^2$ thus cancels in $A(w)^2/s_0(w)$. As $A^2/s$ is independent of $c$, both $A^2/s$ and $P$ extend regularly across the double root. Lemma~\ref{lem:regular} now shows that $R_0/s_0$ is regular there, giving the required double factor.

By degree, $R_0/s_0$ is independent of $w$. Comparing the coefficients of $w_1^4$ gives $\gamma=R_{z_-}/Q(z_-,z_-)$, a smooth one-form. With this choice of $\gamma$, the identity $R_0=s_0\gamma$ extends by continuity to the boundary of the double-root locus. Homogeneity then gives $R=s\gamma$ on the chart and, by continuity, on the omitted real null line.
\end{proof}

\subsection{Restriction to a smooth zero}\label{ss:smooth}

We now prove the vanishing required in Lemma~\ref{lem:divide}. For $g=6$, replace $(s,R)$ by $(ab\,s,ab\,R)$, keeping the same notation. This leaves $\alpha$ unchanged and makes the two nonzero eigenvalues of $A^2/s$ reciprocal. Set $\xi=a/b$, $\eta=b/a$ and $p=\xi+\eta$. For $g=4$ we retain the original normalization. With $\ell=\ell_z$, we have in either case
\[
 \D_Xs=2R(X),\qquad \alpha=R/s,\qquad RA=-s\ell.
\]

The last identity extends to the complex cone after clearing the denominator in $\ell=-\alpha A$.

Suppose, to the contrary, that $R\ne0$ at a smooth zero of $s$. The implicit function theorem gives local normal coordinates $(s,\zeta)$ depending smoothly on the base. Write $[F]=F|_{s=0}$ for regular $F$. Shrinking the neighborhood, we have
\begin{equation}\label{eq:residue}
 N=[A],\qquad r=[R]\ne0,\qquad rN=0.
\end{equation}
A local frame identifies the complexified tangent spaces with $E=\mathbb C^d$. From now on $X,Y,Z,U,V$ denote tangent fields and $x,y,z,u,v$ their restrictions to $s=0$.

We shall use two consequences of these coordinates. First, if $[F]=0$ throughout the patch, then $F/s$ is regular, since at fixed base point
\[
 F(s,\zeta)=s\int_0^1\partial_s F(ts,\zeta)\,\dd t.
\]
Second, a horizontal derivative need not be tangent to $s=0$. The product rule gives
\begin{equation}\label{eq:rule}
 [\D_X(sU)]=2r(x)[U].
\end{equation}

\step{Lifting constrained vectors}
For each linear constraint on $x$ or $(x,y)$ along $s=0$, we may restrict to a nonempty open patch of constant rank by choosing a nonvanishing minor of maximal rank. Solving for the corresponding components with the free components fixed extends any solution at a point to a section smooth in the base and holomorphic in $\zeta$. Extending its components constantly in the $s$-direction gives a regular lift $X$. For instance, if $Nx=0$ along the patch, then $[AX]=Nx=0$ there and $AX/s$ is regular. This is why the constraint must hold along the patch even when the desired conclusion is pointwise. Only finitely many such restrictions are needed, and $r\ne0$ persists.

\subsection{A cubic from the Codazzi equation}\label{ss:cubic}

We use the symmetry of $C$ to separate the contributions of distinct eigenspaces of $A$. For $s\ne0$, define the symmetric trilinear form
\[
 \CF(X,Y,W)=C(X,Y,W)
 -\cyc\{\alpha(X)h(AY,W)+\ell(X)h(Y,W)\},
\]
where the sum is cyclic in $X,Y,W$. We claim that $\CF$ vanishes whenever two arguments belong to the same eigenspace of $A$. Indeed, for $Y,W\in E_\lambda$, the calculation in the proof of Proposition~\ref{prop:div} gives
\[
 C(X,Y,W)=(\lambda\alpha(X)+\ell(X))h(Y,W).
\]
This calculation uses only the spectral projection identity and $\D_X\lambda=\lambda\alpha(X)$, so it applies over $\mathbb C$ with a local choice of $\sqrt{s}$. The first cyclic term cancels $C(X,Y,W)$. The other two vanish because $\ell=-\alpha A$ gives $\ell(Y)=-\lambda\alpha(Y)$ and $\ell(W)=-\lambda\alpha(W)$.

\step{A generating function}
For a formal variable $t$, put $X_t=(I-tA)^{-1}X=\sum_{k\ge0}t^kA^kX$. Define the cubics $D_j$ by
\begin{equation}\label{eq:tel}
\begin{aligned}
 \sum_{j\ge0}D_j(X)t^j
 &=\CF(X_t,X_t,X_t)=C(X_t,X_t,X_t)-3\alpha(X)h(AX_t,X_t)
   -3\ell(X_t)h(X,X_t).
\end{aligned}
\end{equation}
To obtain the second line, use $X_t=X+tAX_t$ to write $\alpha(X_t)=\alpha(X)-t\ell(X_t)$. The two terms containing $\ell(X_t)$ then combine by $h(X_t,X_t)-t h(AX_t,X_t)=h(X,X_t)$.

For regular $X$, the only possible pole in the second line of \eqref{eq:tel} comes from $\alpha(X)=R(X)/s$. By self-adjointness, the coefficient of $t^j$ in $h(AX_t,X_t)$ is
\[
 \sum_{k=0}^j h(A^{k+1}X,A^{j-k}X)=(j+1)h(A^{j+1}X,X).
\]
Thus for both $g=4$ and $g=6$ and every $j\ge0$,
\begin{equation}\label{eq:lead}
 sD_j(X)\ \text{is regular},\qquad
 [sD_j(X)]=-3(j+1)r(x)h(N^{j+1}x,x).
\end{equation}
Thus $D_j(X)$ extends regularly across the patch precisely when the right-hand side of \eqref{eq:lead} vanishes throughout the patch.

\step{Three eigenvalues}
For $s\ne0$, write $X=\sum_\lambda X_\lambda$ with $X_\lambda\in E_\lambda$. Only ordered triples of distinct eigenvalues contribute to \eqref{eq:tel}, each giving
\[
 \frac{\CF(X_\lambda,X_\mu,X_\nu)}
 {(1-\lambda t)(1-\mu t)(1-\nu t)}.
\]
For the triple $0,\mu,-\mu$ the denominator is even in $t$. Hence
\begin{equation}\label{eq:3test}
 D_1(X)=0\qquad\text{if }X\in\ker A\oplus E_\mu\oplus E_{-\mu}.
\end{equation}
For $g=4$ this holds for every $X$. Thus $sD_1(X)$ vanishes for $s\ne0$ and, by regularity, also at $s=0$. By \eqref{eq:lead},
\[
 0=-6r(x)h(N^2x,x)\qquad(x\in E).
\]
Since $r\ne0$, cancellation in the polynomial ring followed by polarization gives $N^2=0$ throughout the patch. Hence the nontrivial projection $A^2/(a^2s)$ extends regularly, contradicting Lemma~\ref{lem:regular}.

\step{Five eigenvalues}
Assume henceforth that $g=6$. Since $A^2/s$ has spectrum $\{0,\xi,\eta\}$ with $\xi\eta=1$, we have
\begin{equation}\label{eq:J}
 s^2P=A^4-psA^2+s^2I,\qquad \mJ=A^3-psA,\qquad B'=\mJ/s.
\end{equation}
Thus $AB'=-s(I-P)$, and $B'$ acts by $-s/\mu$ on $E_\mu$ for $\mu\ne0$ and by zero on $\ker A$.

Multiply \eqref{eq:tel} by the product of all five factors $1-\lambda t$,
\[
 (1-\xi st^2)(1-\eta st^2)=1-pst^2+s^2t^4.
\]
For each contributing triple, its denominator cancels three factors, leaving a polynomial of degree at most two. Comparing the coefficients of $t^3$ and $t^2$ gives
\begin{equation}\label{eq:5test}
 D_3=psD_1,\qquad D_2(X)-psD_0(X)=3\CF(PX,B'X,B'X).
\end{equation}
Indeed, the quadratic coefficient is zero if the omitted eigenvalues include zero. For the triple $0,\mu,\nu$, it is the product of the two omitted eigenvalues. Since the product of all four nonzero eigenvalues is $\xi\eta s^2=s^2$, this coefficient is $s^2/(\mu\nu)=(-s/\mu)(-s/\nu)$, exactly the product of the corresponding multipliers of $B'$. The factor three counts the possible positions of the zero eigenvalue.

The first identity in \eqref{eq:5test} and \eqref{eq:lead} with $j=1$ show that $D_3(X)=p(sD_1(X))$ is regular. Applying \eqref{eq:lead} with $j=3$, we obtain
\[
 0=[sD_3(X)]=-12r(x)h(N^4x,x).
\]
As in the case $g=4$, cancellation and polarization give $N^4=0$. Thus $A^4/s$ is regular, and \eqref{eq:J} shows that $P$ has at most a simple pole.

\subsection{The projection onto the zero eigenspace}\label{ss:first}

We now examine the possible simple poles of $P$ and $B'$. For their regular numerators and the corresponding restrictions, write
\[
\begin{aligned}
 \mK&=sP=A^4/s-pA^2+sI, & K&=[\mK],\qquad B_0=[A^4/s]=K+pN^2,\\
 \mJ&=sB'=A^3-psA,      & J&=[\mJ]=N^3.\\
\end{aligned}
\]
If $K$ vanished on an open patch, $P$ would extend regularly there, contrary to Lemma~\ref{lem:regular}. We may therefore assume $K\ne0$ and, as in Section~\ref{ss:smooth}, that $N,K,J$ and $(x,y)\mapsto Jx-Ky$ have constant rank. From $AP=PA=0$ and $P^2=P$,
\[
 A\mK=\mK A=0,\qquad \mK^2=s\mK,\qquad NK=KN=0.
\]

To see how $r$ acts on $\im K$, apply the product rule to $\mK=sP$. Writing $m=\rank P$ and using $\D_Xs=2R(X)$ and \eqref{eq:div}, we get
\begin{equation}\label{eq:divK}
 \Div_{\D}\mK=2P R^\sharp+s\Div_{\D}P
             =mR^\sharp-(d-2)P R^\sharp.
\end{equation}
Since the left-hand side is regular and $d\ge5$, $PR^\sharp$ is regular, and so is $RP$ by self-adjointness. Hence
\[
 rK=[sRP]=0,\qquad rB_0=rK+p(rN)N=0.
\]
Write $\ell_j=[\ell A^j]=\ell_0N^j$. The identity $RA=-s\ell$ gives $\ell A^3=-R(A^4/s)$, whence $\ell_3=0$.

We write $K(x,y)=h(Kx,y)$ and similarly for $J,B_0$. In identities on $s=0$, we use $C$ for $[C]$ and abbreviate $h(N^jx,x)$ to $M_j$.

\begin{lemma}\label{lem:kernelN}
One has $K(\ker N)=0$. Moreover, if $Z$ is regular and $AZ=0$, then $r([Z])=0$.
\end{lemma}

\begin{proof}
We derive two identities for the restriction of $C$, first by differentiating $A^4$ and then by extracting the coefficient of $t^3$ in \eqref{eq:tel}. The combination of the two will isolate $K$.

Differentiate $A^4=s(A^4/s)$ along $X$ and pair with $Y,Z$. For $j+k=3$, the corresponding term on the left is
\[
 h(A^k T_X A^jY,Z)=C(X,A^jY,A^kZ)-\ell(X)h(A^3Y,Z).
\]
Restricting by \eqref{eq:rule} and collecting the four equal corrections gives
\begin{equation}\label{eq:partial3}
 \sum_{j+k=3} C(x,N^jy,N^kz)=2r(x)B_0(y,z)+4\ell_0(x)J(y,z).
\end{equation}

In the cubic term of \eqref{eq:tel}, the index triples $(3,0,0)$, $(2,1,0)$ and $(1,1,1)$ have $3,6$ and $1$ permutations, respectively. The term involving $\alpha(X)$ contributes $-12r(x)B_0(x,x)$ to $[D_3(X)]$, since $h(A^4X,X)/s$ restricts to $B_0(x,x)$. Using $[D_3(X)]=p[sD_1(X)]=-6p\,r(x)M_2$ and $\ell_3=0$, we obtain
\[
\begin{aligned}
 &3C(Jx,x,x)+6C(x,Nx,N^2x)+C(Nx,Nx,Nx)\\
 &\quad=12r(x)B_0(x,x)-6p\,r(x)M_2
      +3\{\ell_0(x)M_3+\ell_1(x)M_2+\ell_2(x)M_1\}.
\end{aligned}
\]
For $y=z=x$ the left-hand side of \eqref{eq:partial3} is $2C(Jx,x,x)+2C(x,Nx,N^2x)$. Subtracting three times that identity eliminates the mixed term. Since $B_0-pN^2=K$, we get
\begin{equation}\label{eq:diag}
\begin{aligned}
 C(Nx,Nx,Nx)-3C(Jx,x,x)
   ={}6r(x)K(x,x)-9\ell_0(x)M_3+3\ell_1(x)M_2+3\ell_2(x)M_1.
\end{aligned}
\end{equation}

\step{Variation in a kernel direction}
Let $z\in\ker N$. Taking $y=x$ in \eqref{eq:partial3} leaves only the term with $k=0$, so $C(Jx,x,z)=2r(x)K(x,z)$. Replace $x$ by $x+\tau z$ in \eqref{eq:diag}. Each $M_j$ with $j\ge1$ is unchanged by self-adjointness, and $\ell_1(z)=\ell_2(z)=0$. Comparing the linear terms gives
\[
 -6C(Jx,x,z)=6r(z)K(x,x)+12r(x)K(x,z)-9\ell_0(z)J(x,x).
\]
Substitution yields
\begin{equation}\label{eq:Kz}
 8r(x)K(x,z)+2r(z)K(x,x)=3\ell_0(z)J(x,x).
\end{equation}

\step{Lifting the kernel direction}
Lift $z$ to a regular field $Z$ with $N[Z]=0$ along the patch. Then $V=AZ/s$ is regular. Since $\mK A=0$ and $RA=-s\ell$,
\[
 \mK V=0,\qquad \mK Z=A^3V-pA^2Z+sZ,\qquad \ell(Z)=-R(V).
\]
Writing $v=[V]$ and restricting gives
\[
 Kv=0,\qquad Kz=Jv,\qquad \ell_0(z)=-r(v),\qquad K(z,z)=h(v,Jz)=0.
\]
In \eqref{eq:Kz}, replace $x$ successively by $x+\tau z$ and $x+\tau v$. Using $Jz=Kv=0$ and $J(x,v)=K(x,z)$, the linear terms give
\[
 12r(z)K(x,z)=0,\qquad 8r(v)K(x,z)=-6r(v)K(x,z).
\]
If $Kz\ne0$, then $r(z)=r(v)=\ell_0(z)=0$, so \eqref{eq:Kz} would give $r(x)K(x,z)=0$ identically, although neither factor vanishes identically. Thus $Kz=0$.

For the second assertion, take the given field $Z$ with $AZ=0$. Then $v=0$, so $\ell_0(z)=0$ and \eqref{eq:Kz} reduces to $r(z)K(x,x)=0$ for all $x$. Since $K\ne0$ is self-adjoint, $r(z)=0$.
\end{proof}

\subsection{Subtracting a vector in the zero eigenspace}\label{ss:second}

The second identity in \eqref{eq:5test} involves $PX$ and $B'X$. The first extends regularly if $Kx=0$ along the patch. For the second, we can use the freedom to subtract a vector in $\ker A$. Indeed, since $\CF$ vanishes when two arguments lie in $\ker A$,
\[
 \CF(PX,B'X,B'X)=\CF(PX,B'X-PY,B'X-PY).
\]
The difference $B'X-PY$ is regular if $Jx=Ky$. These two conditions lead us to consider
\[
 \BB=\ker K,\qquad \LL=\{x:Jx\in\im K\}=(J\BB)^{\perp_h}.
\]
Indeed, $\im K=(\ker K)^\perp$, so $Jx\in\im K$ if and only if $h(x,Jb)=0$ for all $b\in\BB$. In particular, $J(\BB,\LL)=0$.

\begin{lemma}\label{lem:orthogonal}
We have
\begin{equation}\label{eq:twoSpaces}
 r(x)J(x,x)=0\qquad\text{for }x\in\BB\cup\LL.
\end{equation}
Moreover, $\BB+\ker J=E$, $r|_{\ker J}\ne0$ and $\ell_2|_{\ker J}=0$. If $J\ne0$, then $r|_{\BB}=0$.
\end{lemma}

\begin{proof}
For $x\in\BB$, choose a lift with $Kx=0$ along the patch. Then $Z=PX$ is regular and $AZ=0$, so $Nz=0$ and $r(z)=0$ by Lemma~\ref{lem:kernelN}. Put $W=X-Z$. Since $PW=0$, the right-hand side of the second identity in \eqref{eq:5test} vanishes. Thus $D_2(W)=p(sD_0(W))$ is regular by \eqref{eq:lead} with $j=0$. Applying the same formula with $j=2$ and using $Jz=0$ gives
\[
 0=[sD_2(W)]=-9r(x-z)J(x-z,x-z)=-9r(x)J(x,x).
\]

\step{Vectors in $\LL$}
For $x\in\LL$, choose $y$ with $Jx=Ky$ and lift the pair subject to this constraint along $s=0$. Then
\[
 V=B'X-PY=\frac{\mJ X-\mK Y}{s}
\]
is regular. Put $U=\mK X$ and $v=[V]$. Since $AB'=-s(I-P)$ and $PB'=0$, we have
\begin{equation}\label{eq:vectorv}
 AV=U-sX,\qquad \mK V=-\mK Y,\qquad Nv=Kx,\qquad Kv=-Jx.
\end{equation}
Subtracting $PY$ as above, we obtain from \eqref{eq:5test}
\begin{equation}\label{eq:replace}
 \frac{s}{3}\big(D_2(X)-psD_0(X)\big)=\CF(U,V,V).
\end{equation}
Since $sD_0(X)$ is regular, $[s^2D_0(X)]=0$. Thus the left-hand side restricts to $-3r(x)J(x,x)$ by \eqref{eq:lead}.

\step{Cancellation on the right}
Since $AU=0$, we have $\ell(U)=0$ and $h(AV,U)=0$. By symmetry, $C(U,V,V)=C(V,U,V)$, and differentiating $A\mK=0$ gives $(\D_V A)U=-A(\D_V\mK)X$. Consequently,
\[
\begin{aligned}
 \CF(U,V,V)
 &=h((\D_V A)U,V)-\alpha(U)h(AV,V)-\ell(V)h(U,V)\\
 &=-h((\D_V\mK)X,AV)-R(X)h(U,V)+R(U)h(X,V).
\end{aligned}
\]
In the second line we used $AV=U-sX$ and $\ell(V)=-\alpha(AV)=R(X)-\alpha(U)$. The two terms involving $\alpha(U)h(U,V)$ cancel, leaving a regular expression.

Differentiating $\mK^2=s\mK$ along $V$ and pairing with $X,X$ gives
\[
 2h((\D_V\mK)X,U)=2R(V)h(U,X)+s\,h((\D_V\mK)X,X).
\]
Since $[AV]=[U]$, the first term in the last expression for $\CF(U,V,V)$ restricts to $-r(v)K(x,x)$. Also, $h(Kx,v)=h(x,Kv)=-J(x,x)$ and $rK=0$. Thus \eqref{eq:replace} restricts to
\[
 -3r(x)J(x,x)=-r(v)K(x,x)+r(x)J(x,x),
\]
or equivalently,
\begin{equation}\label{eq:auxiliary}
 4r(x)J(x,x)=r(v)K(x,x).
\end{equation}

\step{Varying the lift}
To eliminate $r(v)$, replace $X$ by $X+\tau V$ while keeping $Y$ fixed. By \eqref{eq:vectorv}, $N^2v=NKx=0$, so $Jv=0$ throughout the patch. Thus the new pair still satisfies $J(x+\tau v)=Ky$, and $B'V=\mJ V/s$ is regular. The corresponding auxiliary field is
\[
 V_\tau=B'(X+\tau V)-PY=V+\tau B'V.
\]
Although $V_\tau$ varies with $\tau$, its restriction satisfies $r([V_\tau])=r(v)$, since
\[
 [R(B'V)]=[-\ell(A^2V-psV)]=-\ell_0(N^2v)=0.
\]
Since $J(x+\tau v,x+\tau v)=J(x,x)$, comparing the linear terms in \eqref{eq:auxiliary} gives
\[
 4r(v)J(x,x)=2r(v)K(x,v)=-2r(v)J(x,x).
\]
If $J(x,x)\ne0$, then $r(v)=0$ and hence $r(x)=0$ by \eqref{eq:auxiliary}. This proves \eqref{eq:twoSpaces} on $\LL$.

\step{The two subspaces}
If $x\in\BB\cap\LL$, then $Nv=Kx=0$ in \eqref{eq:vectorv}. Lemma~\ref{lem:kernelN} gives $Kv=0$, so $Jx=0$. Thus $\BB\cap\LL=\BB\cap\ker J$. Since $\LL=(J\BB)^{\perp_h}$,
\[
 \dim\LL=d-\dim J\BB=d-\dim\BB+\dim(\BB\cap\ker J).
\]
Consequently, $\BB+\LL=E$.

For $S=\BB$ or $\LL$, if $r|_S\ne0$, then \eqref{eq:twoSpaces} and polarization give $J(S,S)=0$. Since $J(\BB,\LL)=0$ and $\BB+\LL=E$, this implies $S\subset\ker J$. In particular, if $r|_{\BB}\ne0$, then $J\BB=0$, so $\LL=E$ and the same argument gives $J=0$.

Suppose $J\ne0$. Then $r|_{\BB}=0$, so $r|_{\LL}\ne0$ because $\BB+\LL=E$. The preceding argument gives $\LL\subset\ker J$, and the reverse inclusion follows from the definition of $\LL$. We conclude that
\begin{equation}\label{eq:split}
 \ker K+\ker J=E,\qquad r|_{\ker J}\ne0.
\end{equation}

Both assertions hold trivially if $J=0$.

Finally, take $x\in\ker J$ and $Y=0$ in the construction of \eqref{eq:auxiliary}. Then $V=B'X$ is regular and $r(v)=[R(B'X)]=-\ell_2(x)$. Hence $\ell_2(x)K(x,x)=0$ on $\ker J$. By \eqref{eq:split}, $K(x,x)$ cannot vanish identically there, since $K(b+x,b+x)=K(x,x)$ for $b\in\ker K$ and $K\ne0$. It follows that $\ell_2|_{\ker J}=0$.
\end{proof}

\subsection{Removing an opposite pair on one vector}\label{ss:pair}

We return to the three-eigenvalue argument of Section~\ref{ss:cubic}. If a regular field $X'$ has no component in the $\eta$-eigenspace of $A^2/s$ for $s\ne0$, then \eqref{eq:3test} gives $D_1(X')=0$. By \eqref{eq:lead}, it suffices to find one such field for which $r(x')h(N^2x',x')\ne0$. The operator used to remove the pair may itself have a pole.

\step{The leading term}
Set $H=K+\tfrac p4N^2$. We first prove that
\begin{equation}\label{eq:kerJ}
 H(\ker J)\subset(\ker J)^\perp=\im J.
\end{equation}
For $x\in\ker J$, taking $y=z=x$ in \eqref{eq:partial3} gives
\[
 C(x,Nx,N^2x)=r(x)B_0(x,x).
\]
Lift $x$ subject to $Jx=0$ along $s=0$, so that $A^3X=sY$ for a regular field $Y$. The identity $\D_{AX}s=2R(AX)=-2s\ell(X)$ shows that differentiation along $AX$ preserves divisibility by $s$. In particular,
\[
 \D_{AX}h(A^3X,X)
 =s\big(\D_{AX}h(Y,X)-2\ell(X)h(Y,X)\big).
\]
Thus the derivative vanishes on restriction. Expanding the left-hand side, the two terms involving $\D_{AX}X$ vanish separately at $s=0$, since each pairs with $A^3X$. The remaining terms are
\[
 h(T_{AX}A^2X,X)+h(T_{AX}AX,AX)+h(T_{AX}X,A^2X).
\]
By \eqref{eq:C}, each contributes the correction $-\ell_1(x)M_2$. It follows that
\[
 2C(x,Nx,N^2x)+C(Nx,Nx,Nx)=3\ell_1(x)M_2.
\]
On $\ker J$ we have $M_3=0$ and, by Lemma~\ref{lem:orthogonal}, $\ell_2(x)=0$. Hence \eqref{eq:diag} reduces to
\[
 C(Nx,Nx,Nx)=6r(x)K(x,x)+3\ell_1(x)M_2.
\]
Combining these identities and using $B_0=K+pN^2$ gives
\[
 0=r(x)(2B_0+6K)(x,x)=8r(x)h(Hx,x).
\]
Since $r|_{\ker J}\ne0$, cancellation and polarization give $h(Hx,y)=0$ for $x,y\in\ker J$, proving \eqref{eq:kerJ}.

\step{Removing the pair}
The operator $P+(p/4)A^2/s$ has leading coefficient $H$ at $s=0$. On the $\eta$-eigenspace it acts by the scalar $p\eta/4$. Subtracting this scalar multiple of the identity leaves the leading coefficient unchanged. We therefore set
\begin{equation}\label{eq:G}
 \mG=P+\frac p4\left(\frac{A^2}{s}-\eta I\right),\qquad [s\mG]=H.
\end{equation}
On the eigenspaces corresponding to $0,\xi,\eta$, respectively, $\mG$ acts by
\[
 c_0=1-\tfrac p4\eta=\tfrac{3-\eta^2}{4}>0,\qquad
 c_+=\tfrac p4(\xi-\eta)>0,\qquad 0.
\]
If $\mG$ were regular, $(I-\mG/c_0)(I-\mG/c_+)$ would be a regular projection onto the $\eta$-eigenspace, contrary to Lemma~\ref{lem:regular}. This argument also covers $c_0=c_+$, i.e., $\xi=\sqrt3$. In particular, $J$ cannot vanish on an open patch, for then \eqref{eq:kerJ} would give $H=0$ and \eqref{eq:G} would make $\mG$ regular.

\step{Choosing the vector}
Restrict to a patch where $J\ne0$ and $H$ has constant rank. By \eqref{eq:split} and the proof of Lemma~\ref{lem:orthogonal}, neither $r(u)$ nor $K(u,u)$ vanishes identically on $\ker J$. Choose $u\in\ker J$ with $r(u)K(u,u)\ne0$. To make $\mG X$ regular, we need an initial value in $\ker H$. By \eqref{eq:kerJ}, $Hu\in\im J$, while $HN=(p/4)J$ since $KN=0$. We can therefore choose $y$ with $Hu=HNy$. Then $x=u-Ny$ satisfies
\[
 Hx=0,\qquad r(x)=r(u),\qquad K(x,x)=K(u,u),
\]
where the last two equalities follow from $rN=KN=0$.

Lift $x$ subject to $Hx=0$ along the patch. Then $[s\mG X]=Hx=0$, so $X'=\mG X$ is regular. For $s\ne0$, we have $PX'=c_0PX$, and $X'-PX'$ lies in the $\xi$-eigenspace of $A^2/s$. Hence
\[
 \mK X'=c_0\mK X,\qquad A^2X'=\xi(sI-\mK)X'.
\]
Restricting to $s=0$ gives $Kx'=c_0Kx$ and $N^2x'=-\xi Kx'$. Since $x'-c_0x\in\ker K$ and $r|_{\ker K}=0$ by Lemma~\ref{lem:orthogonal},
\[
 r(x')=c_0r(x),\qquad K(x',x')=c_0^2K(x,x).
\]
For $s\ne0$, $X'$ lies in the sum of the eigenspaces of $A$ corresponding to $0$ and $\pm\sqrt{\xi s}$. Thus \eqref{eq:3test} gives $D_1(X')=0$. The regular function $sD_1(X')$ therefore vanishes also at $s=0$. By \eqref{eq:lead}, this gives the contradiction
\[
 0=[sD_1(X')]=-6r(x')h(N^2x',x')
             =6\xi c_0^3r(x)K(x,x)\ne0.
\]

\begin{proof}[Conclusion of the proof of Proposition~\ref{prop:single}]
We have proved that $R$ vanishes at every smooth zero of $s$. Lemma~\ref{lem:divide} now shows that $\alpha_z=R/s$ is independent of the null direction, since the rescaling for $g=6$ leaves this ratio unchanged. Thus $\iota_{T_i}\Om=0$ by \eqref{eq:direct}. As $\rank Q\ge2$, Proposition~\ref{prop:vertical} gives $\Om=0$ and $\omega_i=0$. In the canonical scale, \eqref{eq:horizontal} then gives $\alpha_Z=0$, hence $\alpha_z=0$ for every null $z$ with $s>0$.
\end{proof}

\section{Flatness for four and six principal curvatures}
\label{sec:finish}

We now establish the flatness of the 
connection $\rho$ 
for $g=4$ and $6$, without assuming irreducibility.
In view of Propositions~\ref{prop:cycle} and~\ref{prop:single},
it remains to consider the case where the Gram form of some
curvature sphere map has rank one.

\begin{lemma}\label{lem:rankone}
Let $g\ge4$. If the Gram form $Q$ associated with some
family $i$ has rank one on an open set, then $\Om=0$ there.
\end{lemma}

\begin{proof}
Choose a lift $Y=B\colA_i$ descending to $N_i$ and
restrict $Z$ to a local section of $\pi_i$ to obtain
a normal field $Z_0$ on $N_i$.

By \eqref{eq:Gram} and the positive definiteness of the
trace pairing on self-adjoint endomorphisms, the linear
map $z\mapsto A_z$ has rank one. Since $Q(Z_0,Z_0)=1$,
we have
\[
  A_z=Q(z,Z_0)A_{Z_0},\qquad
  s=Q(z,z)=Q(z,Z_0)^2.
\]
In particular, for every null vector $z$ with $s>0$,
the eigenspaces of $A_z$ coincide with those of $A_{Z_0}$.

Let $P$ be the orthogonal projection onto any one of the
eigenspaces of $A_{Z_0}$. By Lemma~\ref{lem:null}, $P$
is smooth and has constant rank strictly between $0$
and $d$. Since $P$ is a spectral projection of $A_z$
independent of $z$, so is its divergence. It follows
from \eqref{eq:inverse} that $\alpha_z$ is independent
of the null direction. Hence \eqref{eq:direct} gives
\[
  \iota_{T_i}\Om=0.
\]
On the other hand, all shape operators commute, so
\eqref{eq:curvature} yields
\[
  \Om(X^h,U^h)=h([A_Z,A_{SZ}]X,U)=0.
\]
Thus $\Om=0$.
\end{proof}

Combining the preceding lemma with the results of
Sections~\ref{sec:parallel} and~\ref{sec:single},
we obtain the following flatness theorem.

\begin{theorem}\label{thm:flat}
Let $f$ be a proper Dupin hypersurface with $g=4$ or $g=6$ and constant Lie curvatures. Then the curvature form $\Omega=0$. Moreover, in any common frame with $\rho=0$, all focal Gram forms are parallel. 
\end{theorem}

\begin{proof}
Suppose, to the contrary, that $\Om$ is nonzero on
some nonempty open set $U$. By
Proposition~\ref{prop:single}, the Gram form of every
family is a square on the null cone throughout $U$.

For each $i$, let $U_i$ be the subset of $U$ where
the corresponding Gram form has rank at least two.
Since $Q(Z,Z)=1$, its rank is always positive.
Thus $U_i$ is open and, by Lemma~\ref{lem:rankone},
its complement has empty interior in $U$.
Consequently,
$
  \bigcap_{i=1}^g U_i
$
is a dense open subset of $U$. On this intersection,
all the hypotheses of Proposition~\ref{prop:cycle}
are satisfied, so $\Om=0$, a contradiction.

The parallelism of the focal Gram forms now follows
from Proposition~\ref{prop:parallel}.
\end{proof}

\begin{proof}[Proof of Theorem~\ref{thm:A} and
Corollary~\ref{cor:compact}]
By Theorem~\ref{thm:flat}, the common scale connection
is flat. Theorem~\ref{thm:B} then implies that $f$ is
Lie equivalent to an open subset of a complete
isoparametric hypersurface in $\mathbb S^n$.
The asserted values of the Lie curvatures and the
multiplicity relations $m_{i+2}=m_i$ follow from
\eqref{eq:ratios}. For $g=6$, all principal curvatures
have the same multiplicity $m\in\{1,2\}$ by
\cite[Theorem~22]{CR}.
This proves Theorem~\ref{thm:A}.

If $f$ is compact and connected, then it is irreducible
by \cite[Theorem~25]{CCJ}, since $g>2$.
Theorem~\ref{thm:A} therefore applies. The transformed
Legendre image is both open and compact in the connected
Legendre lift of the complete isoparametric hypersurface.
Hence it coincides with the entire lift, proving
Corollary~\ref{cor:compact}.
\end{proof}
\section*{Statements and Declarations}

\phantomsection\addcontentsline{toc}{section}
{Statements and Declarations}

\noindent\textbf{Acknowledgements}\quad J.Q. Ge is partially supported by the NSFC (No.~12571049) and the Fundamental Research Funds for the Central Universities. T.Z. Li is supported by the NSFC (No.~12071028). Z.X. Xie is partially supported by the NSFC (No.~12671061) and the Fundamental Research Funds for the Central Universities. Y. Zhou is partially supported by the Fundamental Research Funds for the Central Universities. Z.X. Xie thanks C. Zhao for his help with the AI tools used in this work, and J.B. Yin for telling him that he had also obtained an AI-generated proof of the Cecil-Chi-Jensen conjecture. 

\par\smallskip
\noindent\textbf{Use of generative AI}\quad The authors contributed the initial mathematical ideas, including the geometric insights inspired by the M\"obius geometry of Wintgen ideal submanifolds. ChatGPT developed these ideas into detailed proofs. AI tools produced the first draft. The authors reorganized the manuscript and partially rewrote it in their own style, clarifying the motivation behind the main steps so that the proofs are easier to follow. The authors take full responsibility for the correctness of the results and arguments in this paper.

\begingroup\small

\endgroup
\end{document}